%% file: main.tex
\documentclass[11pt,a4paper]{article}

\usepackage[utf8]{inputenc}
\usepackage[T1]{fontenc}
\usepackage{lmodern}
\usepackage[margin=2.5cm]{geometry}
\usepackage{amsmath,amssymb,amsthm,mathtools}
\usepackage{booktabs}
\usepackage{xcolor}
\usepackage{graphicx}
\usepackage{caption}
\usepackage[authoryear,round]{natbib}
\usepackage[colorlinks=true,linkcolor=blue!50!black,citecolor=blue!50!black,urlcolor=blue!50!black]{hyperref}
\usepackage{enumitem}
\usepackage[section]{placeins}

\newtheorem{theorem}{Theorem}
\newtheorem{lemma}{Lemma}
\newtheorem{proposition}{Proposition}

\newcommand{\Spd}{\mathcal S^p_{++}}
\newcommand{\tr}{\operatorname{tr}}
\newcommand{\etr}{\operatorname{etr}}
\newcommand{\eig}{\operatorname{eig}}
\newcommand{\GL}{\mathrm{GL}}

\newcommand{\W}{\mathrm{W}}
\newcommand{\dd}{\mathrm{d}}
\newcommand{\Haar}{H}
\newcommand{\caff}{\mathcal C_{1-\alpha}}
\newcommand{\N}{\mathrm N}
\newcommand{\R}{\mathbb R}
\newcommand{\Prob}{\mathrm P}
\newcommand{\E}{\mathrm E}

\graphicspath{{figures/}{./}}
\makeatletter
\def\input@path{{tables/}{./}}
\makeatother

\title{Exact optimal inference for normal covariance matrices}
\author{Jos\'e E. Chac\'on\thanks{Departamento de Matem\'aticas, Universidad de Extremadura, 06006 Badajoz, Spain. E-mail: \texttt{jechacon@unex.es}}}
\date{December 29, 2026}

\begin{document}
\maketitle

\begin{abstract}
The likelihood ratio test for the covariance matrix of a normal distribution must be modified to be unbiased. In a seemingly unrelated line of research, Hooper obtained the affine-equivariant confidence regions for a covariance matrix with smallest expected measure, for a given family of measures. We connect these two problems, by showing that the only measure in that family whose optimal region inverts an unbiased test is the Haar measure of the cone of positive definite matrices, which leads to the modified likelihood ratio test. We also prove that in more than one dimension there is no uniformly most powerful unbiased test, and we establish a new optimality property of the modified test: it minimizes the integral of the type II error probability, with respect to the Haar measure, among all tests of the same level based on the sample covariance matrix. We extend these results to Bartlett's test for the equality of covariance matrices, and we obtain minimum volume confidence regions for the linear transformations that relate these matrices. When the dimension exceeds the degrees of freedom, we prove that the test based on the nonzero eigenvalues of the sample covariance matrix is unbiased if and only if it is derived from the Haar measure of the dual problem. The tests are calibrated using their exact null distributions, which keeps the nominal level in all scenarios of a numerical study with normal data, whereas each of the asymptotic approximations considered fails in some.


\end{abstract}

\section{Introduction}\label{sec:intro}

Inference about the covariance matrix of a multivariate normal distribution is a classical problem in multivariate analysis, and it is treated in detail in the monographs of \citet{muirhead1982} and \citet{anderson2003}. Apart from being of interest on its own, testing hypotheses about one or several covariance matrices is a usual preliminary step for many other multivariate techniques, whose validity relies on assumptions such as the equality of the covariance matrices of several populations.
Surely the most popular procedure for this problem is the likelihood ratio test (LRT), although it is usually employed in a modified version, where the sample size is replaced with the degrees of freedom of the sample covariance matrix. This seemingly minor modification is quite relevant, since the ordinary LRT is biased \citep{dasgupta1969}, whereas \citet{sugiura1968} proved that the modified test is unbiased.

In practice, the critical value for this test is usually obtained from the limiting chi-squared distribution of the test statistic, possibly after a Bartlett correction \citep[Section~10.8]{anderson2003}. These approximations, however, are designed for a fixed dimension and a large sample size, and it is well known that they become very inaccurate when the dimension is not small compared to the sample size. This has motivated a good deal of recent research about calibrations that are valid in the high-dimensional regime where both quantities are large; see \citet{bai2009} and \citet{jiang2013}. Nevertheless, these proposals are again of an asymptotic nature, so in principle they are not guaranteed to work in low dimension. A different type of solution was proposed by \citet{gupta2014}, who introduced a test statistic whose null distribution can be simulated for any dimension and sample size. There are also many high-dimensional tests that do not come from the likelihood, such as those of \citet{ledoit2002} and \citet{chen2010} for a single sample or that of \citet{cai2013} for two samples, whose calibration is asymptotic as well.

Here we take a different, nonasymptotic approach, by looking at the problem from the perspective of confidence regions. The case of a single variance is illustrative in this sense. There, the interval that minimizes the ratio between its endpoints is precisely the one that inverts the uniformly most powerful unbiased (UMPU) test \citep{tate1959,lehmann2022}. Notice that minimizing this ratio is the same as minimizing the length of the interval in the logarithmic scale, which is the natural scale for this parameter. The initial motivation for this paper was to find out to what extent this optimality can be extended to the matrix case. There, the natural way to measure the volume of a set of covariance matrices is by means of the Haar measure of the cone of positive definite matrices, which is invariant under linear changes of coordinates and under matrix inversion.

Confidence regions for the covariance matrix of minimum volume are already available. The problem of finding invariant confidence sets with smallest expected measure was solved in great generality by \citet{hooper1982}, and the covariance matrix is one of his examples. For a certain family of measures he obtained the optimal affine-equivariant region. On the other hand, from the testing perspective, \citet{dasgupta1973} studied the class of tests related to the LRT. Their results on the power functions of these tests imply that all of them are biased, with the only exception of the modified LRT.

To the best of our knowledge, these two lines of research have not been connected so far. The goal of this paper is to establish this connection, to explore its consequences for other testing problems about covariance matrices, and to study the practical performance of the resulting exact procedures. The main contributions are the following.

First, we show that the tests that invert the optimal regions of Hooper are precisely those in the class of Das Gupta and Giri. When these results are combined it follows that the Haar measure is the only member of the family considered by Hooper that leads to an unbiased test, which is the modified LRT, whereas the use of the Lebesgue measure always leads to a biased test. This provides a new, geometric explanation for the modification of the LRT. In the univariate case this is the UMPU test. We prove that in higher dimension there is no UMPU test, by finding explicitly the most powerful unbiased test against some families of alternatives, so a different optimality criterion is needed. To that end, we propose to use the integrated type II error as a global criterion, and we show that the modified LRT with exact critical value minimizes it among all the tests of the same level based on the sample covariance matrix. To the best of our knowledge, this optimality property was not known.

Second, we show that the same ideas are by no means limited to the one-sample problem. For two samples, we construct exact confidence regions for the symmetric linear transformation that makes the two covariance matrices equal, which plays the role of the ratio of the standard deviations in the univariate case, and we extend all the previous results to this setting. In particular, we show that the region of minimum volume with respect to the Haar measure corresponds to Bartlett's modified LRT for the equality of covariance matrices, which is the basis for the popular test of \citet{box1949}, and that again the Haar measure is the only one within its family that leads to an unbiased test. Moreover, we prove that this test minimizes the integrated type II error among all the invariant tests of the same level. We also prove that these properties hold for an arbitrary number of samples.

Third, we consider the case where the dimension is not smaller than the sample size, in which the sample covariance matrix is singular. For this situation, \citet{srivastava2006} proposed an adapted version of the modified LRT, which is based on the nonzero eigenvalues and is obtained by exchanging the roles of the dimension and the degrees of freedom. We show that this test can also be derived from the Haar measure, now for the set of positive definite matrices whose order equals the degrees of freedom, and we prove that it is unbiased against all the alternatives, a property that is lost for the tests derived from any other measure of the same family. To the best of our knowledge, the unbiasedness of this test had not been established before. It does not follow from the classical results by exchanging the dimension and the degrees of freedom, since the dual matrix does not have a Wishart distribution under the alternative. In contrast, its exact null distribution is indeed obtained by means of this exchange, so there is no need to rely on asymptotic approximations.

Finally, we focus on the practical aspects of these procedures. It must be remarked that the exact null distributions of the test statistics are not new. Their moments are classical \citep[Chapter~8]{muirhead1982}, and from them the distributions were expressed as infinite series by \citet{nagarsenker1973b,nagarsenker1974} and by \citet{gupta1984}, although some of these series converge slowly for small samples, or only on a part of the range of the statistic. More recently, \citet{phamgia2009,phamgia2011} decomposed the statistics into independent factors, whose densities involve the Lambert and Meijer functions, and combined them by numerical integration or simulation, whereas \citet{marques2011} developed very accurate near-exact approximations. Besides, the numerical inversion of characteristic functions is known to be a suitable technique for this type of statistics \citep{witkovsky2018}, and for the test of Box with two samples it is already available in the recent R package \texttt{regstat} \citep{loots2026}. Our contribution in this respect is a unified implementation, which employs a single algorithm for all the problems considered, and whose discretization error is bounded explicitly.
We also compare the finite sample performance of the exact calibration with that of the existing approximations, and with the exact test of \citet{gupta2014}. Moreover, we introduce the equivalent sample size of a test, which expresses its integrated type II error in terms of the number of observations. In addition, we propose a tool to visualize the confidence regions for one and for two samples, by means of two-dimensional representations that are valid for any dimension and show at a glance which hypotheses are compatible with the data.

The rest of the paper is structured as follows. Section~\ref{sec:one-sample} deals with the one-sample problem. There, we introduce the Haar measure and the optimal confidence region of \citet{hooper1982}, and we present its connection with the modified LRT, the results about the most powerful unbiased tests and the integrated type II error, and the computation of the exact critical values. Sections~\ref{sec:k} and~\ref{sec:largep} are devoted to the case of several samples and to the case where the dimension exceeds the degrees of freedom, respectively. The main results of a numerical study are given in Section~\ref{sec:sim}, and Section~\ref{sec:example} contains an application to real data, where the confidence region for two samples is represented graphically. We conclude with a discussion in Section~\ref{sec:disc}, where some open problems are also pointed out. All the proofs are given in Section~\ref{sec:proofs} of the supplementary material, which also contains the rest of the numerical results and a further application to real data.

\section{The one-sample problem}\label{sec:one-sample}

Let $X_1,\dots,X_n$ be independent random vectors with distribution $\N_p(\mu,\Sigma)$, where both $\mu\in\R^p$ and $\Sigma\in\Spd$ are unknown and $\Spd$ denotes the cone of $p\times p$ symmetric positive definite matrices. In the one-sample problem the goal is to make inferences about the covariance matrix $\Sigma$; precisely, we are interested in constructing confidence regions for $\Sigma$ and tests for $H_0:\Sigma=\Sigma_0$ for a given $\Sigma_0\in\Spd$.

All the inferential procedures will be based on the unscaled sample covariance matrix
$$
A=\sum_{i=1}^n (X_i-\bar X)(X_i-\bar X)^\top,
$$
which has a Wishart distribution $\W_p(\nu,\Sigma)$, where $\nu=n-1$.
Except for Section~\ref{sec:largep}, it is assumed henceforth that $n\ge p+1$, so that $A$ is nonsingular with probability one and $\W_p(\nu,\Sigma)$ has a density on $\Spd$ \citep[Theorem~3.2.1]{muirhead1982}.

\subsection{The Haar measure and the optimal confidence region}\label{sec:haar}\label{sec:mhv}

For $Y\in\Spd$, we write $\dd Y=\prod_{i\le j}\dd y_{ij}$ for the Lebesgue measure on its $p(p+1)/2$ distinct entries.
The \emph{Haar measure} on $\Spd$ is defined as $\dd\Haar(Y)=|Y|^{-(p+1)/2}\,\dd Y$. Its basic properties, which are well known, are collected in the following lemma. There,  $\GL(p)$ denotes the general linear group, that is, the group of all $p\times p$ nonsingular real matrices, and $\mathcal P_1=\{V\in\Spd:|V|=1\}$ denotes the set of positive definite matrices with unit determinant.

\begin{lemma}\label{lem:haar}
Let $\dd\Haar(Y)=|Y|^{-(p+1)/2}\,\dd Y$ on $\Spd$.
\begin{enumerate}[label=(\roman*),itemsep=1pt]
\item For every nonsingular $C$, the map $Y\mapsto CYC^\top$ is a bijection of $\Spd$ that preserves $\Haar$.
\item The map $Y\mapsto Y^{-1}$ preserves $\Haar$.
\item $\Haar(\Spd)=\infty$, and $\Haar(R)<\infty$ for every compact $R\subset\Spd$.
\item If $Y\in\Spd$ is written as $Y=tV$, with $t=|Y|^{1/p}$ and $V\in\mathcal P_1$, then $\dd\Haar(Y)=\dd t/t\,\times\,\dd\eta(V)$ for a measure $\eta$ on $\mathcal P_1$, which is uniquely determined by this decomposition.
\end{enumerate}
\end{lemma}

Therefore, the Haar measure plays the same role in $\Spd$ as the measure $\dd s/s$ in $(0,\infty)$, for which the volume of an interval is its length in the logarithmic scale.

On the other hand, for the construction of confidence regions for $\Sigma$, note that the affine group acts on the data by $X_i\mapsto CX_i+b$, with $C\in\GL(p)$ and $b\in\R^p$, and this induces the transformations $A\mapsto CAC^\top$ and $\Sigma\mapsto C\Sigma C^\top$. It is thus natural to focus on confidence regions $\mathcal C(A)\subset\Spd$ that depend on the data only through $A$, and that respect this action. Precisely, a region will be called \emph{affine-equivariant} if $\mathcal C(CAC^\top)=\{C\Sigma C^\top:\Sigma\in\mathcal C(A)\}$ for every $C\in\GL(p)$ and almost every $A$. Notice that the Haar volume of an affine-equivariant region does not depend on $A$.

The optimal affine-equivariant confidence region is found in the following result. Consider the family of measures on $\Spd$ given by
\begin{equation}\label{eq:measures}
	|\Sigma|^{(\kappa-p-1)/2}\,\dd\Sigma,\qquad\kappa\in\R.
\end{equation}
For $\kappa=0$ we have the Haar measure, and for $\kappa=p+1$ we have the Lebesgue measure.

\begin{theorem}\label{thm:hooper}
	Let $\kappa\in\R$. Among all the affine-equivariant confidence regions of level $1-\alpha$, the one with smallest measure with respect to~\eqref{eq:measures}, for almost every $A$, is
	\[
	\mathcal C^{(\kappa)}_{1-\alpha}(A)=\bigl\{\Sigma\in\Spd:\ \tr(\Sigma^{-1}A)-(\nu+\kappa)\log|\Sigma^{-1}A|\le k_{\alpha,\kappa}\bigr\},
	\]
	where $k_{\alpha,\kappa}$ is the $(1-\alpha)$-quantile of $\tr(Q)-(\nu+\kappa)\log|Q|$ for $Q\sim\W_p(\nu,I_p)$.
\end{theorem}

This is a slightly stronger version of the result of \citet[Section~6.2]{hooper1982}, who showed that this region minimizes the expected measure. That criterion requires the condition $\nu+\kappa>p-1$, since otherwise the expected measure of all the affine-equivariant regions is infinite. In contrast, the condition is not needed here because the region is optimal for almost every $A$, and not only on average.

All the regions in Theorem~\ref{thm:hooper} can be expressed in terms of only the trace and the determinant of $\Sigma^{-1}A$ or, equivalently, through the arithmetic and the geometric means of its eigenvalues, so they can be represented in the plane for any dimension $p$ (see the left panel of Figure \ref{fig:unbiased}). The geometric mean cannot be greater than the arithmetic mean, and they are equal only if $\Sigma$ is proportional to $A$. For $\kappa>-\nu$, the function that defines $\mathcal C^{(\kappa)}_{1-\alpha}(A)$ is minimized by $\Sigma=A/(\nu+\kappa)$, which can be regarded as the center of the region. For the Haar measure this is the usual unbiased estimator $A/\nu$, and for the Lebesgue measure it is $A/(\nu+p+1)$. 

For the reasons that we will see in Section \ref{sec:one} below, we will be mainly interested in the region for the Haar measure, for which we will simply write $\caff=\mathcal C^{(0)}_{1-\alpha}$ and $k_\alpha=k_{\alpha,0}$. This region is compact, since $\tr(\Sigma^{-1}A)-\nu\log|\Sigma^{-1}A|\to\infty$ whenever some eigenvalue of $\Sigma$ tends to $0$ or to $\infty$.
For $p=1$ that region reduces to the interval $[A/c_2,A/c_1]$ of \citet{tate1959}, where $c_1<\nu<c_2$ are determined by the conditions $c_1^{\nu/2}e^{-c_1/2}=c_2^{\nu/2}e^{-c_2/2}$ and $F_\nu(c_2)-F_\nu(c_1)=1-\alpha$, with $F_\nu$ the $\chi^2_\nu$ distribution function. As noted in the Introduction, this is the interval with coverage $1-\alpha$ that minimizes the ratio $c_2/c_1$ between its endpoints, and it corresponds to the inversion of the UMPU test \citep{lehmann2022}.

The univariate interval is obtained from the pivotal quantity $A/\Sigma\sim\chi^2_\nu$, but some care is needed to extend this idea to $p\ge2$. Since $Q=\Sigma^{-1/2}A\Sigma^{-1/2}\sim\W_p(\nu,I_p)$, it is tempting to conclude that $W=A^{-1/2}\Sigma A^{-1/2}$ is a pivotal quantity with an inverse Wishart distribution. However, if the symmetric square root is used this is not true in general, unless $\Sigma$ is a multiple of the identity matrix. In contrast, the eigenvalues of $W$, which coincide with those of $A^{-1}\Sigma$, do have a pivotal joint distribution. This is all that is needed here, since the affine-equivariant regions are precisely those that are defined in terms of these eigenvalues, as shown in the proof of Theorem~\ref{thm:hooper}.

\subsection{The modified likelihood ratio test}\label{sec:one}

One might think that the choice of the Haar measure among all the measures in~\eqref{eq:measures} is merely a matter of mathematical elegance. Here we show that this is not the case, since it has a direct influence on the statistical properties of the resulting test for $H_0:\Sigma=\Sigma_0$.

Surely the most commonly used test for $H_0:\Sigma=\Sigma_0$ is the modified LRT, which rejects the null hypothesis for large values of
\begin{equation}\label{eq:lrt1}
	-2\log\lambda_1^* = \tr(\Sigma_0^{-1}A)-\nu\log|\Sigma_0^{-1}A| + \nu p(\log\nu-1),
\end{equation}
whose limiting distribution under $H_0$ is $\chi^2_{p(p+1)/2}$ \citep[Section~10.8]{anderson2003}. The only difference with respect to the ordinary LRT is that the sample size $n$ is replaced with the degrees of freedom $\nu$.

More generally, let us consider the family of tests $\phi_m$, for $m>0$, that reject $H_0:\Sigma=\Sigma_0$ whenever
\[
T_m=\tr(\Sigma_0^{-1}A)-m\log|\Sigma_0^{-1}A|>k,
\]
where $k$ is such that $\Prob_{\Sigma_0}(T_m>k)=\alpha\in(0,1)$. This family includes the modified LRT, for $m=\nu$, and also the ordinary LRT, for $m=n$, and it was studied in Section~3 of \citet{dasgupta1973}, where the following properties of the corresponding power functions were obtained.

\begin{theorem}[{\citealp{sugiura1968,dasgupta1973}}]\label{thm:unbiased}
The power function of $\phi_m$ depends on $\Sigma$ only through the eigenvalues of $\Sigma_0^{-1}\Sigma$, and it increases as any of them moves away from $m/\nu$, in either direction. Therefore, the power is minimum for $\Sigma=(m/\nu)\Sigma_0$, and $\phi_m$ is unbiased if and only if $m=\nu$.
\end{theorem}

By combining the previous result with Theorem~\ref{thm:hooper} we immediately obtain the relationship between the measure used to define the volume of the confidence region and the unbiasedness of the test.

\begin{proposition}\label{prop:reference}
For any $\kappa>-\nu$, the test that rejects $H_0:\Sigma=\Sigma_0$ when $\Sigma_0\notin\mathcal C^{(\kappa)}_{1-\alpha}(A)$ is $\phi_{\nu+\kappa}$. Therefore, it is unbiased if and only if $\kappa=0$; that is, if and only if volume is measured with the Haar measure. In this case, it is the modified LRT~\eqref{eq:lrt1} with its exact critical value $k_\alpha+\nu p(\log\nu-1)$.
\end{proposition}

\begin{figure}[!t]
	\centering
	\includegraphics[width=\textwidth]{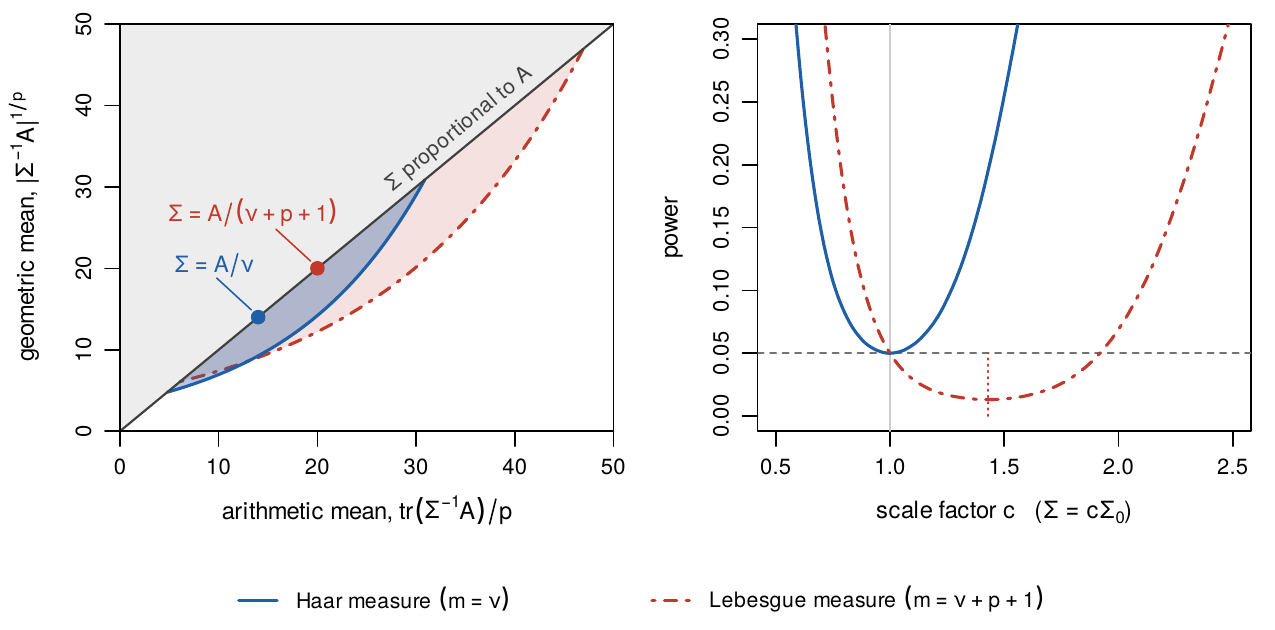}
	\caption{Comparison of the Haar measure ($m=\nu$) and the Lebesgue measure ($m=\nu+p+1$) for $p=5$ and $n=15$. Left: optimal regions of level $0.95$, in terms of the arithmetic and the geometric means of the eigenvalues of $\Sigma^{-1}A$, with their centers marked by dots. No matrix $\Sigma$ corresponds to the points above the diagonal, and the areas in this plane do not represent the volumes of the regions. Right: power of the exactly calibrated tests $\phi_m$ along $\Sigma=c\Sigma_0$ at level $0.05$. The dotted vertical segment indicates the value $c=m/\nu$ for the Lebesgue measure. Only the choice $m=\nu$ is unbiased.}
	\label{fig:unbiased}
\end{figure}

Thus, the modified LRT appears naturally when volume is measured with the Haar measure. The ordinary LRT can also be obtained from this point of view, but it corresponds to $\kappa=1$, for which the measure in~\eqref{eq:measures} does not seem to have any special meaning.
Regarding the Lebesgue measure, we have $\kappa=p+1$ and $m=n+p$, so the corresponding test is biased. This is illustrated in Figure~\ref{fig:unbiased} (right), which shows the power functions of this test and of the modified LRT along scale alternatives. As predicted by Theorem~\ref{thm:unbiased}, the power of the former falls below the nominal level for the values of $c$ between $1$ and $m/\nu$, and it attains its minimum at $c=m/\nu$. For larger values of $c$ it increases again, but in this case it does not recover the nominal level until $c\approx1.92$.

\subsection{Most powerful unbiased tests}\label{sec:umpu}

The modified LRT is unbiased for any $p$ and, in addition, for $p=1$ it is the UMPU test, so it is natural to wonder if it keeps that optimality property for $p\ge2$. The answer is negative. In general, when several parameters are tested at the same time it is not possible to maximize the power in all directions simultaneously \citep[see][]{isaacson1951}. We show that for the covariance matrix it is possible to be more precise, because the most powerful unbiased test can be found explicitly for some families of alternatives.

For $a\in\R^p$, $a\neq0$, the variable $a^\top Aa/(a^\top\Sigma_0a)$ has a $\chi^2_\nu$ distribution under $H_0$. Let $c_1<\nu<c_2$ be the values that define the interval of \citet{tate1959} in Section~\ref{sec:mhv}.

\begin{proposition}\label{prop:umpu}
	Let $\phi_a$ be the test that rejects $H_0:\Sigma=\Sigma_0$ if $a^\top Aa/(a^\top\Sigma_0a)\notin[c_1,c_2]$. Then, $\phi_a$ is unbiased and, among all the unbiased tests of level $\alpha$, it is the only uniformly most powerful one, up to null sets, against the alternatives
	\begin{equation}\label{eq:projalt}
		\Sigma=\Sigma_0+c\,\Sigma_0aa^\top\Sigma_0,\qquad c>-1/(a^\top\Sigma_0a),\ c\neq0.
	\end{equation}
	In consequence, for $p\ge2$ there is no UMPU test of $H_0$.
\end{proposition}

\begin{figure}[!t]
	\centering
	\includegraphics[width=\textwidth]{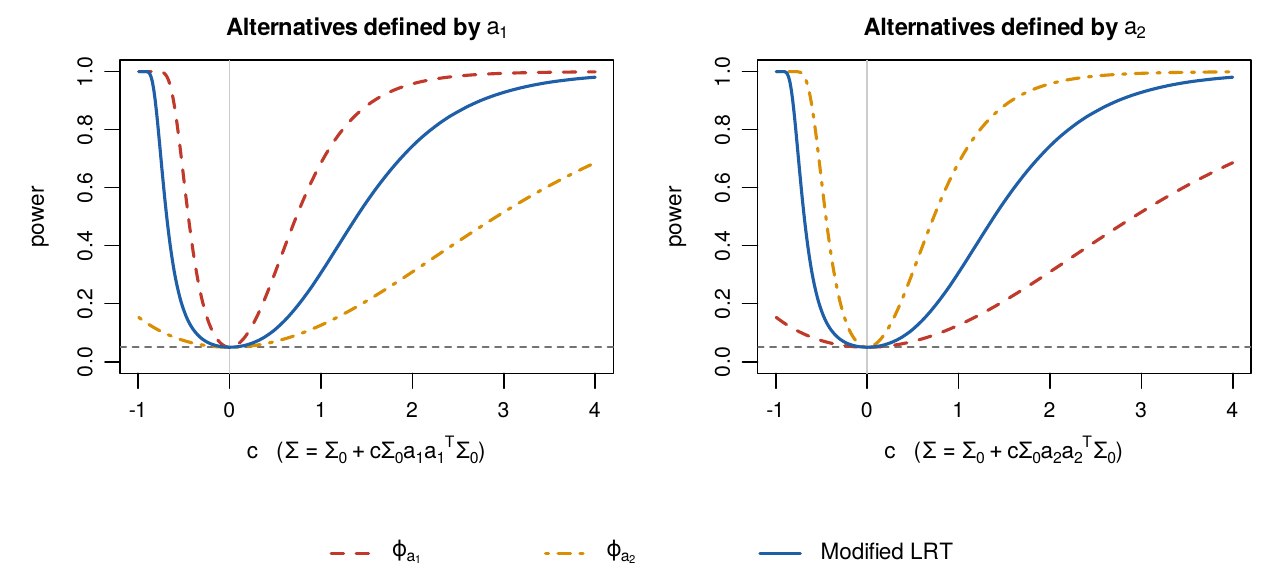}
	\caption{Power at level $0.05$ of the tests $\phi_{a_1}$ and $\phi_{a_2}$ of Proposition~\ref{prop:umpu}, and of the modified LRT, against the alternatives $\Sigma=\Sigma_0+c\,\Sigma_0a_ia_i^\top\Sigma_0$ defined by $a_1$ (left) and by $a_2$ (right), for $p=5$, $n=25$, $a_1^\top\Sigma_0a_1=a_2^\top\Sigma_0a_2=1$ and $a_1^\top\Sigma_0a_2=1/2$. The two panels are the same except that the roles of $\phi_{a_1}$ and $\phi_{a_2}$ are exchanged, because the power of $\phi_{a_2}$ against the alternatives of $a_1$ depends only on $c(a_1^\top\Sigma_0a_2)^2$, which is symmetric in $a_1$ and $a_2$.}
	\label{fig:directions}
\end{figure}

The test $\phi_a$ is just the univariate UMPU test for the variance of $a^\top X_i$. But a test that is optimal for some alternatives can perform badly for others. This is illustrated in Figure~\ref{fig:directions}, which shows the power of the tests $\phi_{a_1}$ and $\phi_{a_2}$ for two vectors $a_1\neq a_2$. Each of them is optimal for its own family of alternatives, but it has much lower power for the other one, whereas the modified LRT represents a compromise between both.

If there is no information about the type of alternative, it seems more reasonable to replace the pointwise comparison of the power functions with a different criterion. Here we adopt a global criterion instead, by considering the integrated type II error. In the following section we show that the modified LRT is optimal in this sense, so it can be regarded as the extension of the univariate UMPU test.

\subsection{Integrated type II error}\label{sec:integrated}

The volume of a confidence region is closely related to the performance of the associated tests. Precisely, \citet{pratt1961} and \citet{ghosh1961} showed that the expected volume of a confidence region equals the integral, over all the false values of the parameter, of the probability that the region covers them. Here we aim to obtain an analogous property for the test itself; that is, for a fixed null hypothesis and integrating over the alternatives. Notice that, since the total mass of the Haar measure is infinite, the integral of the power function is infinite for the tests considered here. Therefore, the sensible criterion is the integrated probability of a type II error.

\begin{theorem}\label{thm:integrated}
Let $\phi(A)\in[0,1]$ be the rejection probability of an arbitrary test of $H_0:\Sigma=\Sigma_0$ based on $A$, possibly randomized. Then,
\[
\int_{\Spd}\E_\Sigma\{1-\phi(A)\}\,\dd\Haar(\Sigma)=\int_{\Spd}\{1-\phi(Y)\}\,\dd\Haar(Y).
\]
In particular, for a nonrandomized test the integrated probability of a type II error is the Haar measure of its acceptance region. In consequence, among all the tests of level $\alpha$ based on $A$, the modified LRT with exact critical value minimizes the integrated probability of a type II error, and the minimum equals the Haar volume of $\caff(A)$.
\end{theorem}

Thus, the size of the acceptance region, as measured by the Haar measure, has a clear statistical meaning. For invariant tests, the optimality of the modified LRT could also be deduced from Theorem~\ref{thm:hooper}, by using the identity of Pratt and Ghosh and the fact that the probability of covering a false value depends only on the eigenvalues of $\Sigma_0^{-1}\Sigma$. However, Theorem~\ref{thm:integrated} shows that when the null hypothesis is fixed there is no need to restrict the attention to invariant tests.

In contrast, the tests $\phi_a$ of Proposition~\ref{prop:umpu} have an infinite integrated type II error for $p\ge2$, because their acceptance regions contain matrices that are arbitrarily close to being singular, and the density $|Y|^{-(p+1)/2}$ of the Haar measure is not integrable there. That is, having the maximum power for a particular type of alternative comes at the cost of the worst possible performance from this global point of view.

It should be kept in mind that this is an optimality property with respect to an improper weight function, which gives infinite mass to the set of alternatives. Thus, it does not imply that the modified LRT is more powerful than other tests against each particular alternative, which is impossible by Proposition~\ref{prop:umpu}.
Its power will be compared with the maximum power that an unbiased test can attain against the scale alternatives $\Sigma=c\Sigma_0$, and with that of another exact test, in Section~\ref{sec:one-sim}.

\subsection{Exact computation of the critical values}\label{sec:exact}

Of course, the previous results would be of little use in practice if it were not possible to compute the exact critical value $k_\alpha$. \citet{hooper1982} suggested the use of simulation methods to that goal. Here we use the following well-known representation for the distribution of the test statistic, both under the null hypothesis and under the alternative, which is an immediate consequence of the Bartlett decomposition.

\begin{proposition}\label{prop:exact}
Let $Q\sim\W_p(\nu,I_p)$ and $m>0$. Then
\[
\tr(Q)-m\log|Q|\ \overset{d}{=}\ \sum_{i=1}^p\bigl(C_i-m\log C_i\bigr)+D,
\]
where $C_i\sim\chi^2_{\nu-i+1}$ and $D\sim\chi^2_{p(p-1)/2}$ are independent. Its characteristic function is
\[
\varphi(t)=(1-2\mathrm it)^{-p(p-1)/4}\prod_{i=1}^p\frac{\Gamma(k_i/2-\mathrm imt)}{\Gamma(k_i/2)}\,2^{-\mathrm imt}(1-2\mathrm it)^{-(k_i/2-\mathrm imt)},\qquad k_i=\nu-i+1.
\]
More generally, if $\Sigma_0^{-1}\Sigma$ has eigenvalues $d_1,\dots,d_p$, then $\tr(\Sigma_0^{-1}A)-m\log|\Sigma_0^{-1}A|\overset{d}{=}\sum_{j=1}^p\{d_j(C_j+G_j)-m\log(d_jC_j)\}$ with independent $G_j\sim\chi^2_{j-1}$ ($G_1=0$). Here, all the powers and logarithms take their principal values, and $\Gamma(z)$ is only evaluated for $\operatorname{Re}(z)>0$.
\end{proposition}

The null distribution function $F$ can be obtained from this result by numerical inversion. The statistic is bounded from below by $\tau=pm(1-\log m)$, so denote by $L(s)=e^{s\tau}\varphi(\mathrm is)$ the Laplace transform of its distance to $\tau$, which is well defined for $\operatorname{Re}(s)>0$. The Fourier-series method of \citet{abate1992} is based on the fact that, for $u,a>0$ and $s_j=(a+2\pi\mathrm ij)/(2u)$,
\begin{equation}\label{eq:euler}
u^{-1}e^{a/2}\Bigl[\tfrac12 s_0^{-1}L(s_0)+\sum_{j=1}^\infty(-1)^j\operatorname{Re}\big\{s_j^{-1}L(s_j)\big\}\Bigr]=F(\tau+u)+\varepsilon,\qquad 0\le\varepsilon\le\frac{e^{-a}}{1-e^{-a}} ,
\end{equation}
so the discretization error can be made as small as desired. We take $a=22.9$, for which $\varepsilon<1.2\times10^{-10}$, and the alternating series is computed by Euler summation with $75$ terms. The logarithm of the gamma function is the analytic one in $\{\operatorname{Re}(z)>0\}$ that takes real values on $(0,\infty)$, and it is evaluated using the Stirling series.

The same algorithm will be used for the rest of the test statistics in this paper. To check its accuracy, we compared it with the closed form expressions of $F$ that exist for $p=1$, for one and two samples, and with a direct numerical integration of the characteristic function in Proposition~\ref{prop:exact}. In all the cases considered the differences were smaller than $2\times10^{-9}$ so, although they are obtained numerically, we will refer to these critical values as exact. They also agree with the published tables of \citet{nagarsenker1973b} and \citet{gupta1984}, except for a few entries that seem to be inaccurate.

Each of them is computed in less than $0.2$ seconds, and the differences with respect to the asymptotic critical values are remarkable. For instance, at level $0.05$ the exact ones are $62\%$ larger for $p=10$ and $n=13$, and $59\%$ larger for $p=20$ and $n=25$. It is to be remarked that all the optimality properties described above are lost if the asymptotic critical value is employed because, in that case, the test is not even of level $\alpha$.

\section{Comparison of covariance matrices}\label{sec:k}

Suppose now that we have $k\ge2$ independent samples from normal distributions with covariance matrices $\Sigma_1,\dots,\Sigma_k$, and sample sizes $n_j\ge p+1$ for $j\in\{1,\dots,k\}$. Let us denote by $X_{ji}$, for $i\in\{1,\dots,n_j\}$, the observations in the $j$-th sample. Let $A_1,\dots,A_k$ be the unscaled sample covariance matrices, and write $\nu_j=n_j-1$ and $\nu=\sum_j\nu_j$. The goal is to compare the covariance matrices and, in particular, to test the null hypothesis $H_0:\Sigma_1=\dots=\Sigma_k$. First, we focus on the case $k=2$, where all the results for the one-sample problem have a counterpart. The extension to an arbitrary number of samples is given in Section~\ref{sec:ksamples}.

\subsection{Confidence regions for two samples}\label{sec:tworegion}

For $p=1$, two variances are usually compared by means of a confidence interval for their ratio. To extend this idea to the matrix case, let $\Delta\in\Spd$ be the matrix such that
$
\Sigma_1=\Delta\Sigma_2\Delta.$
This matrix exists and it is unique; precisely, $\Delta=\Sigma_2^{-1/2}(\Sigma_2^{1/2}\Sigma_1\Sigma_2^{1/2})^{1/2}\Sigma_2^{-1/2}$. In other words, $\Delta$ is the only symmetric and positive definite matrix such that the transformed observations $\Delta X_{2i}$ have the same covariance matrix as the observations of the first sample. Moreover, the map $x\mapsto\Delta x$ is the solution of the optimal transport problem from $\N_p(0,\Sigma_2)$ to $\N_p(0,\Sigma_1)$ with quadratic cost (\citealp[Section~1.6.3]{panaretos2020}).

Hence, in the two-sample problem we are interested in constructing confidence regions for $\Delta$ and tests for $H_0:\Delta=\Delta_0$ for a given $\Delta_0\in\Spd$. The most important case is $\Delta_0=I_p$, which corresponds to $\Sigma_1=\Sigma_2$, and the general case reduces to it by replacing the observations of the second sample with $\Delta_0X_{2i}$. Notice that this reduction is not possible for other extensions of the ratio of variances, such as $\Psi=\Sigma_2^{-1/2}\Sigma_1\Sigma_2^{-1/2}$. Although $\Psi=I_p$ is also equivalent to $\Sigma_1=\Sigma_2$, for $p\ge2$ the transformation associated with a different value of $\Psi$ depends in general on the unknown matrix $\Sigma_2$.

The advantage of $\Delta$ is that $\Delta A_2\Delta\sim\W_p(\nu_2,\Sigma_1)$ is independent of $A_1\sim\W_p(\nu_1,\Sigma_1)$. Hence, if $\eig(Y)$ denotes the ordered eigenvalues of $Y$, then $\eig(A_1^{-1}\Delta A_2\Delta)$ is a pivotal quantity, with the same distribution as $\eig(Q_1^{-1}Q_2)$ for independent $Q_j\sim\W_p(\nu_j,I_p)$. In consequence, for any set $S$ the coverage probability of the region
\begin{equation}\label{eq:tworegions}
\mathcal D(A_1,A_2)=\bigl\{\Delta\in\Spd:\ \eig(A_1^{-1}\Delta A_2\Delta)\in S\bigr\}
\end{equation}
does not depend on $\Sigma_1$ and $\Sigma_2$. As in Section~\ref{sec:haar}, it is necessary to use the eigenvalues here, since the distribution of the matrix $A_1^{-1/2}\Delta A_2\Delta A_1^{-1/2}$ depends on the choice of the square root \citep{olkin1964}, and it is not pivotal for the symmetric one.

It remains to define the size of these regions. Each value of $\Delta$ is identified with the unscaled sample covariance matrix of the transformed second sample, $\Delta A_2\Delta$, and the map $\Delta\mapsto\Delta A_2\Delta$ is a bijection of $\Spd$. Therefore, the size of $\mathcal D(A_1,A_2)$ can be measured by using the measures in~\eqref{eq:measures} for the set $\{\Delta A_2\Delta:\Delta\in\mathcal D(A_1,A_2)\}$. For $p=1$ and the Haar measure, this is twice the length of the interval for the ratio of the standard deviations in the logarithmic scale. The following result is the analogue of Theorem~\ref{thm:hooper}.

\begin{theorem}\label{thm:tworegion}
Let $\kappa\in\R$ and
\[
M_\kappa(Y_1,Y_2)=\nu\log|Y_1+Y_2|-(\nu_1+\kappa)\log|Y_1|-(\nu_2-\kappa)\log|Y_2| .
\]
Among all the confidence regions of the form~\eqref{eq:tworegions} of level $1-\alpha$, the one for which $\{\Delta A_2\Delta:\Delta\in\mathcal D(A_1,A_2)\}$ has the smallest measure with respect to~\eqref{eq:measures}, for almost every $A_1$ and $A_2$, is
\[
\mathcal D^{(\kappa)}_{1-\alpha}(A_1,A_2)=\bigl\{\Delta\in\Spd:\ M_\kappa(A_1,\Delta A_2\Delta)\le q_{\alpha,\kappa}\bigr\},
\]
where $q_{\alpha,\kappa}$ is the $(1-\alpha)$-quantile of $M_\kappa(Q_1,Q_2)$ for independent $Q_1\sim\W_p(\nu_1,I_p)$ and $Q_2\sim\W_p(\nu_2,I_p)$.
\end{theorem}

\begin{figure}[!t]
\centering
\includegraphics[width=0.55\textwidth]{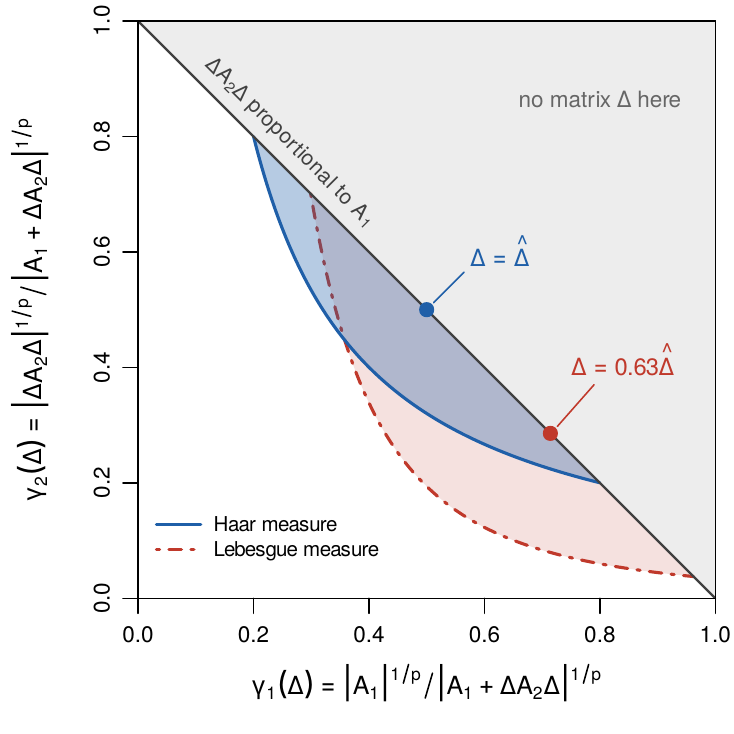}
\caption{Optimal regions of level $0.95$ for $\Delta$, with respect to the Haar measure ($\kappa=0$) and the Lebesgue measure ($\kappa=p+1$), in terms of $\gamma_1(\Delta)$ and $\gamma_2(\Delta)$, for $p=5$ and $n_1=n_2=15$. Their centers are marked by dots. No matrix $\Delta$ corresponds to the points above the line $\gamma_1(\Delta)+\gamma_2(\Delta)=1$, and the areas in this plane do not represent the sizes of the regions.}
\label{fig:twosample}
\end{figure}

As in the one-sample problem, all the regions in Theorem~\ref{thm:tworegion} can be represented in the plane for any dimension $p$. Let us denote by
\[
\gamma_1(\Delta)=\frac{|A_1|^{1/p}}{|A_1+\Delta A_2\Delta|^{1/p}}\qquad\text{and}\qquad\gamma_2(\Delta)=\frac{|\Delta A_2\Delta|^{1/p}}{|A_1+\Delta A_2\Delta|^{1/p}}
\]
the geometric means of the eigenvalues of $A_1(A_1+\Delta A_2\Delta)^{-1}$ and $\Delta A_2\Delta(A_1+\Delta A_2\Delta)^{-1}$, respectively. The sum of these two matrices is the identity, so the arithmetic means of their eigenvalues add up to one. Hence, $\gamma_1(\Delta)+\gamma_2(\Delta)\le1$, with equality only if $\Delta A_2\Delta$ is proportional to $A_1$. Moreover, $M_\kappa(A_1,\Delta A_2\Delta)=-p\{(\nu_1+\kappa)\log\gamma_1(\Delta)+(\nu_2-\kappa)\log\gamma_2(\Delta)\}$, so the regions can be expressed in terms of only $\gamma_1(\Delta)$ and $\gamma_2(\Delta)$, as shown in Figure~\ref{fig:twosample}. For $-\nu_1<\kappa<\nu_2$, the function $M_\kappa(A_1,\Delta A_2\Delta)$ is minimized by the matrix $\Delta$ such that $\Delta A_2\Delta/(\nu_2-\kappa)=A_1/(\nu_1+\kappa)$, which can be regarded as the center of the region. For the Haar measure this is the matrix $\widehat\Delta$ that transforms one sample covariance matrix into the other; that is, $\widehat\Delta(A_2/\nu_2)\widehat\Delta=A_1/\nu_1$. For the Lebesgue measure it is a smaller multiple of $\widehat\Delta$.

Again, we are mainly interested in the Haar measure, for which we write $\mathcal D_{1-\alpha}=\mathcal D^{(0)}_{1-\alpha}$. In that case it is irrelevant which one of the two samples is transformed. Indeed, if their roles are exchanged then $\Delta$ is replaced with $\Delta^{-1}$, the optimal region for this parameter is $\{\Delta^{-1}:\Delta\in\mathcal D_{1-\alpha}(A_1,A_2)\}$, and its Haar volume is the same by Lemma~\ref{lem:haar}(ii). For $p=1$ the region $\mathcal D_{1-\alpha}(A_1,A_2)$ is the interval for the ratio of the standard deviations that minimizes the ratio between its endpoints, and it corresponds to the inversion of the UMPU test \citep[Section~5.3]{lehmann2022}.

\subsection{The modified likelihood ratio test for two samples}\label{sec:twolrt}

For the null hypothesis $H_0:\Sigma_1=\Sigma_2$, the modified LRT introduced by \citet{bartlett1937}, on which the $M$ test of \citet{box1949} is based, rejects for large values of
\begin{equation}\label{eq:lrt2}
-2\log\lambda_2^*=\nu\log|(A_1+A_2)/\nu|-\nu_1\log|A_1/\nu_1|-\nu_2\log|A_2/\nu_2| ,
\end{equation}
where the sample sizes of the ordinary LRT have been replaced with the degrees of freedom. The unbiasedness of this test was proved in \citet{sugiura1968}, and \citet{srivastava1978} showed that its power function is also monotone. In contrast, \citet{dasgupta1969} showed that the ordinary LRT is biased if the sample sizes are different.

Since $H_0$ is equivalent to $\Delta=I_p$, each of the regions in Theorem~\ref{thm:tworegion} provides a test for this hypothesis. Again, the modification of the LRT is a consequence of using the Haar measure to define the size of the region, and this is the only choice that leads to an unbiased test.

\begin{proposition}\label{prop:tworeference}
For any $\kappa\in\R$, the test that rejects $H_0:\Sigma_1=\Sigma_2$ when $I_p\notin\mathcal D^{(\kappa)}_{1-\alpha}(A_1,A_2)$ is unbiased if and only if $\kappa=0$; that is, if and only if volume is measured with the Haar measure. In this case, it is the modified LRT~\eqref{eq:lrt2} with exact critical value.
\end{proposition}

The ordinary LRT corresponds to $\kappa=(n_2-n_1)/(n_1+n_2)$, which equals zero only if the two samples have the same size, in agreement with the result of \citet{dasgupta1969}, whereas the Lebesgue measure corresponds to $\kappa=p+1$. For $-\nu_1<\kappa<\nu_2$ the previous proposition can also be deduced from \citet{dasgupta1973}. They considered the critical regions of the form $|A_1|^a|A_2|^{b-a}/|A_1+A_2|^b\le\lambda$ with $0<a<b$, and showed that such a test is biased against the alternatives for which the eigenvalues of $\Sigma_1\Sigma_2^{-1}$ lie between $1$ and $a(\nu_1+\nu_2)/(b\nu_1)$.

\subsection{Most powerful unbiased tests for two samples}\label{sec:twoumpu}

For $p=1$ the modified LRT is the UMPU test for the equality of two variances. As it happens for a single sample, this property is lost for $p\ge2$, although the most powerful unbiased test can be found explicitly for some families of alternatives.

For $a\in\R^p$, $a\neq0$, let us denote $B_a=a^\top A_1a/\{a^\top(A_1+A_2)a\}$, whose distribution under $H_0$ is $\mathrm{Beta}(\nu_1/2,\nu_2/2)$. Moreover, let $0<b_1<b_2<1$ be such that $b_1^{\nu_1/2}(1-b_1)^{\nu_2/2}=b_2^{\nu_1/2}(1-b_2)^{\nu_2/2}$ and the interval $[b_1,b_2]$ has probability $1-\alpha$ for that distribution.

\begin{proposition}\label{prop:twoumpu}
Let $\phi_a$ be the test that rejects $H_0:\Sigma_1=\Sigma_2$ if $B_a\notin[b_1,b_2]$. Then, $\phi_a$ is unbiased and, among all the unbiased tests of level $\alpha$, it is the only uniformly most powerful one, up to null sets, against the alternatives
\begin{equation}\label{eq:rankone}
\Sigma_1=\Sigma_2+c\,\Sigma_2aa^\top\Sigma_2,\qquad c>-1/(a^\top\Sigma_2a),\ c\neq0 .
\end{equation}
In consequence, for $p\ge2$ there is no UMPU test of $H_0$.
\end{proposition}

The test $\phi_a$ is just the univariate UMPU test for the equality of the variances of $a^\top X_{1i}$ and $a^\top X_{2i}$, and the gain in power can be considerable. For instance, for $p=3$, $n_1=n_2=15$ and $\alpha=0.05$, against the alternative~\eqref{eq:rankone} for which the variance of $a^\top X_{1i}$ is four times that of $a^\top X_{2i}$, the power of $\phi_a$ is $0.71$, and that of the modified LRT is $0.35$. However, $\phi_a$ is useless for other types of departure from the null hypothesis, since its power equals $\alpha$ whenever $a^\top\Sigma_1a=a^\top\Sigma_2a$.

\subsection{Integrated type II error for two samples}\label{sec:twointegrated}

As in the one-sample problem, instead of looking for the maximum power against some particular alternatives, we can consider the integrated type II error as a global criterion. Here there are two unknown covariance matrices, so one of them is fixed and we integrate with respect to the other one. A test with rejection probability $\phi(A_1,A_2)$ will be called affine invariant if $\phi(CA_1C^\top,CA_2C^\top)=\phi(A_1,A_2)$ for every $C\in\GL(p)$.

\begin{theorem}\label{thm:integrated2}
Let $\phi(A_1,A_2)\in[0,1]$ be the rejection probability of an arbitrary test of $H_0:\Sigma_1=\Sigma_2$ based on $A_1$ and $A_2$, possibly randomized. Then, for every $\Sigma_1\in\Spd$,
\[
\int_{\Spd}\E_{\Sigma_1,\Sigma_2}\{1-\phi(A_1,A_2)\}\,\dd\Haar(\Sigma_2)=\E_{\Sigma_1}\Bigl[\int_{\Spd}\{1-\phi(A_1,Y)\}\,\dd\Haar(Y)\Bigr].
\]
If the test is affine invariant, then the right-hand side equals $\int_{\Spd}\{1-\phi(I_p,Y)\}\,\dd\Haar(Y)$, which does not depend on $\Sigma_1$. In consequence, among all the affine-invariant tests of level $\alpha$, the modified LRT with exact critical value minimizes the integrated probability of a type II error, and the minimum equals the Haar volume of $\{\Delta A_2\Delta:\Delta\in\mathcal D_{1-\alpha}(A_1,A_2)\}$.
\end{theorem}

For affine-invariant tests the result is the same if $\Sigma_2$ is fixed and we integrate with respect to $\Sigma_1$, by Lemma~\ref{lem:haar}(ii). Unlike in Theorem~\ref{thm:integrated}, here the optimality is restricted to the class of invariant tests, because the null hypothesis does not specify the value of the common covariance matrix. The tests $\phi_a$ do not belong to this class, but the first identity in the theorem shows that their integrated type II error is infinite for $p\ge2$, for the same reason as in Section~\ref{sec:integrated}.

\subsection{Extension to more than two samples}\label{sec:ksamples}

Finally, let us consider an arbitrary number $k\ge2$ of samples. To test $H_0:\Sigma_1=\dots=\Sigma_k$, the modified LRT rejects for large values of
\begin{equation}\label{eq:lrtk}
-2\log\lambda_k^*=\nu\log\Bigl|\sum_{j=1}^kA_j/\nu\Bigr|-\sum_{j=1}^k\nu_j\log|A_j/\nu_j| ,
\end{equation}
and its unbiasedness was proved in \citet{perlman1980}. The previous approach can be extended to this problem by taking one of the populations as a reference, say the first one. For $j\in\{2,\dots,k\}$, let $\Delta_j\in\Spd$ be the matrix such that $\Sigma_1=\Delta_j\Sigma_j\Delta_j$, so that $H_0$ is equivalent to $\Delta_2=\dots=\Delta_k=I_p$. The matrices $A_1,\Delta_2A_2\Delta_2,\dots,\Delta_kA_k\Delta_k$ are independent, with distributions $\W_p(\nu_j,\Sigma_1)$. Therefore, a simultaneous confidence region for $(\Delta_2,\dots,\Delta_k)$, whose coverage probability does not depend on $\Sigma_1,\dots,\Sigma_k$, is given by
\begin{equation}\label{eq:kregions}
\mathcal D(A_1,\dots,A_k)=\bigl\{(\Delta_2,\dots,\Delta_k):\ (A_1,\Delta_2A_2\Delta_2,\dots,\Delta_kA_k\Delta_k)\in R\bigr\},
\end{equation}
where $R$ is any affine-invariant set; that is, such that $(CY_1C^\top,\dots,CY_kC^\top)\in R$ for every $(Y_1,\dots,Y_k)\in R$ and $C\in\GL(p)$. For $k=2$ these are the regions in~\eqref{eq:tworegions}. The size of such a region is defined as the product Haar measure of the corresponding set of matrices $(\Delta_2A_2\Delta_2,\dots,\Delta_kA_k\Delta_k)$. Let us write
\[
M(Y_1,\dots,Y_k)=\nu\log\Bigl|\sum_{j=1}^kY_j\Bigr|-\sum_{j=1}^k\nu_j\log|Y_j| ,
\]
which reduces to $M_0(Y_1,Y_2)$ for $k=2$. Notice that~\eqref{eq:lrtk} equals $M(A_1,\dots,A_k)$ plus a constant.

\begin{theorem}\label{thm:ksample}
Let $q_\alpha$ be the $(1-\alpha)$-quantile of $M(Q_1,\dots,Q_k)$ for independent $Q_j\sim\W_p(\nu_j,I_p)$.
\begin{enumerate}[label=(\roman*),itemsep=1pt]
\item Among all the confidence regions of the form~\eqref{eq:kregions} of level $1-\alpha$, the one with minimum product Haar measure, for almost every $A_1,\dots,A_k$, is
\[
\mathcal D_{1-\alpha}(A_1,\dots,A_k)=\bigl\{(\Delta_2,\dots,\Delta_k):\ M(A_1,\Delta_2A_2\Delta_2,\dots,\Delta_kA_k\Delta_k)\le q_\alpha\bigr\}.
\]
The test that rejects $H_0$ when $(I_p,\dots,I_p)\notin\mathcal D_{1-\alpha}(A_1,\dots,A_k)$ is the modified LRT~\eqref{eq:lrtk} with exact critical value.
\item For any test with affine-invariant rejection probability $\phi(A_1,\dots,A_k)\in[0,1]$, and for every $\Sigma_1\in\Spd$,
\begin{multline*}
\int_{\Spd}\!\!\cdots\int_{\Spd}\E_{\Sigma_1,\dots,\Sigma_k}\{1-\phi(A_1,\dots,A_k)\}\,\dd\Haar(\Sigma_2)\cdots\dd\Haar(\Sigma_k)\\
=\int_{\Spd}\!\!\cdots\int_{\Spd}\{1-\phi(I_p,Y_2,\dots,Y_k)\}\,\dd\Haar(Y_2)\cdots\dd\Haar(Y_k).
\end{multline*}
In consequence, among all the affine-invariant tests of level $\alpha$, the modified LRT with exact critical value minimizes the integrated probability of a type II error, and the minimum is the size of the region in (i).
\end{enumerate}
\end{theorem}

The choice of the first population as a reference does not affect the test, and it is not difficult to check that the integrated type II error of an affine-invariant test is also the same if any other of the covariance matrices is fixed instead of $\Sigma_1$.

The exact distribution of the test statistic is obtained as in Section~\ref{sec:exact}. Under $H_0$, the density of the matrices $A_1^{-1/2}A_jA_1^{-1/2}$, $j\in\{2,\dots,k\}$, with respect to the product Haar measure is proportional to $e^{-M/2}$ when the common covariance matrix is $I_p$ (see Lemma~\ref{lem:density} in the supplementary material), so the moments of $e^{-M}$ are ratios of normalizing constants. Precisely, if $\Gamma_p$ denotes the multivariate gamma function then
\[
\E(e^{-sM})=\frac{\Gamma_p(\nu/2)}{\Gamma_p(\nu/2+\nu s)}\prod_{j=1}^k\frac{\Gamma_p(\nu_j/2+\nu_js)}{\Gamma_p(\nu_j/2)},\qquad\operatorname{Re}(s)>0,
\]
which agrees with the moments in \citet[Section~8.2]{muirhead1982}. Since the minimum value of $M$ is $p(\nu\log\nu-\sum_j\nu_j\log\nu_j)$, the exact critical values and $p$-values are obtained from~\eqref{eq:euler} for any $k\ge2$.

To conclude this section, we show that the Haar measure is again the only choice that leads to an unbiased test.

\begin{proposition}\label{prop:kreference}
Let $\kappa\in\R$. If the size of the regions~\eqref{eq:kregions} is defined by using the measure~\eqref{eq:measures} for each of the matrices $\Delta_jA_j\Delta_j$, instead of the Haar measure, then the optimal region of level $1-\alpha$ is of the form
\[
\Bigl\{(\Delta_2,\dots,\Delta_k):\ M(A_1,\Delta_2A_2\Delta_2,\dots,\Delta_kA_k\Delta_k)+\kappa\sum_{j=2}^k\log\frac{|\Delta_jA_j\Delta_j|}{|A_1|}\le q\Bigr\},
\]
and the test that rejects $H_0$ when $(I_p,\dots,I_p)$ does not belong to this region is unbiased if and only if $\kappa=0$; that is, if and only if it is the modified LRT~\eqref{eq:lrtk} with exact critical value.
\end{proposition}

\section{The case of more variables than degrees of freedom}\label{sec:largep}

So far it has been assumed that $n\ge p+1$. If $\nu<p$ then the matrix $A$ is singular and the statistic~\eqref{eq:lrt1} is not even defined. However, $\Sigma_0^{-1}A$ still has $\nu$ nonzero eigenvalues $b_1,\dots,b_\nu$ with probability one, and it is natural to try to define a test based on them. This possibility was already mentioned in \citet{ledoit2002}, and it was developed by \citet{srivastava2006}, who adapted the modified LRT for $\Sigma=\Sigma_0$ to the case $\nu<p$ by exchanging the roles of $p$ and $\nu$, both in the test statistic and in the asymptotic expansion of its null distribution. In this section we show that the Haar measure is again helpful to understand this test, and that it allows us to establish some finite sample properties for which, to the best of our knowledge, no proof was available.

The key idea is duality. The matrix $\Sigma_0^{-1/2}A\Sigma_0^{-1/2}$ has the same distribution as $ZZ^\top$, where $Z$ is a $p\times\nu$ matrix whose columns are independent with distribution $\N_p(0,\Psi)$ for $\Psi=\Sigma_0^{-1/2}\Sigma\Sigma_0^{-1/2}$. Its nonzero eigenvalues are those of the $\nu\times\nu$ matrix $B=Z^\top Z$, which is nonsingular if $\nu\le p$ and, under $H_0:\Sigma=\Sigma_0$, has distribution $\W_\nu(p,I_\nu)$. Hence, under the null hypothesis the dimension and the degrees of freedom simply exchange their roles. For $m>0$ we consider the tests $\widetilde\phi_m$ of level $\alpha$ that reject $H_0$ for large values of
\[
\widetilde T_m=\tr(\Sigma_0^{-1}A)-m\sum_{i=1}^\nu\log b_i=\tr(B)-m\log|B| .
\]

\begin{theorem}\label{thm:dual}
Assume that $\nu\le p$.
\begin{enumerate}[label=(\roman*),itemsep=1pt]
\item Under $H_0$, the exact distribution of $\widetilde T_m$ is the one given in Proposition~\ref{prop:exact} with the roles of $p$ and $\nu$ exchanged.
\item The acceptance region of $\widetilde\phi_m$ is the highest density region of the null distribution of $B$ with respect to the measure $|B|^{-s}\,\dd B$ on the set of $\nu\times\nu$ positive definite matrices, with $s=(m+\nu+1-p)/2$. In particular, $m=p$ corresponds to the Haar measure.
\item The test $\widetilde\phi_m$ is unbiased, against all the alternatives $\Sigma\neq\Sigma_0$, if and only if $m=p$.
\end{enumerate}
\end{theorem}

Therefore, the correct multiplier for the logarithms of the nonzero eigenvalues is the dimension $p$, and not the degrees of freedom $\nu$. This is precisely the choice of \citet{srivastava2006}, since $-2$ times the logarithm of his statistic equals $\widetilde T_p$ plus a constant, so Theorem~\ref{thm:dual} provides a justification for his proposal in finite samples, and once more the Haar measure is the only one within its family that leads to an unbiased test. Notice that for $p=\nu$ the statistic $\widetilde T_p$ coincides with that of the modified LRT. Thus, the two cases can be summarized by saying that the multiplier has to be $\max\{p,\nu\}$, with the understanding that only the nonzero eigenvalues are taken into account.

\section{Numerical study}\label{sec:sim}

\subsection{Methods and design}

We conducted a simulation study to compare the finite sample performance of the exact calibration with that of the existing approximations. The main results are presented here, and the remaining ones can be found in Section~\ref{sec:addnum} of the supplementary material.

For the one-sample and the $k$-sample problems, four methods to obtain the critical value of the modified LRT were considered. The first one, denoted $\chi^2$, uses the limiting distribution, which has $p(p+1)/2$ and $(k-1)p(p+1)/2$ degrees of freedom, respectively. The second one, labeled Bartlett or Box, is the $\chi^2$ approximation after a Bartlett correction \citep{box1949,anderson2003}. The third one is designed for the high-dimensional case. For one sample it is the random matrix theory (RMT) correction of \citet{bai2009}, with $n$ replaced with $\nu$ according to the substitution principle of \citet{zheng2015}, and for $k$ samples it is based on the central limit theorem (CLT) of \citet{jiang2013}; both of them are used as one-sided tests. Finally, the exact method employs the critical values computed as in Section~\ref{sec:exact}. Sizes are obtained from $20{,}000$ replicates, so that the Monte Carlo standard error at level $0.05$ is $0.0015$, and common random numbers are used for the power curves.

\subsection{Size}\label{sec:size}

The empirical sizes at level $0.05$ of the one-sample tests are shown in Table~\ref{tab:size}. The $\chi^2$ approximation is clearly not reliable unless $p$ is very small. The Bartlett correction is quite successful for moderate values of $n$, but it also fails when $p$ is close to $n$, with sizes of $0.18$ for $(p,n)=(10,13)$ and $0.52$ for $(p,n)=(20,23)$. The behavior of the RMT correction is just the opposite. As expected, it improves as $p$ increases, but for $p=2$ its size is about $0.10$ no matter the sample size. In contrast, the size of the exact test ranges from $0.046$ to $0.053$ over all the scenarios considered, and these small deviations are in agreement with the Monte Carlo error. Similar conclusions about the asymptotic calibrations were obtained in the simulation study of \citet{gupta2014} for data with known mean.

\begin{table}[!t]
\centering\small
\caption{Empirical size at level $0.05$ of the one-sample tests of $H_0:\Sigma=\Sigma_0$, with four calibrations of the modified LRT ($20{,}000$ replicates). RMT is the correction of \citet{bai2009}.}
\label{tab:size}
\input{tab_size_main.tex}
\end{table}

The sizes of the tests for the equality of two and three covariance matrices, for balanced and unbalanced designs, are shown in Table~\ref{tab:sizek} of the supplementary material. The conclusions are the same as for a single sample. The $\chi^2$ approximation is even less reliable in this case, and for $p=20$ its size is $0.32$ for two samples and $0.43$ for three, even if the sample sizes are equal to $100$. The size with Box's correction is close to the nominal level if all the samples are large enough, but for $p=20$ and samples of size $25$ it is $0.33$ for $k=2$ and $0.48$ for $k=3$. Moreover, it is enough that one of the samples is small for this problem to appear, since for $(n_1,n_2)=(25,100)$ the size is $0.31$. The CLT method has a size of about $0.10$ for $p=2$, and it decreases slowly to $0.06$ for $p=20$. In contrast, the size of the exact method is between $0.047$ and $0.053$ in all the scenarios.

The same happens for the test $\widetilde\phi_p$ of Section~\ref{sec:largep}, with $p\ge n$, whose sizes are shown in Table~\ref{tab:sizelargep} of the supplementary material. The size of the exact method is again between $0.047$ and $0.053$, and the test of \citet{ledoit2002} with its asymptotic critical value is also quite reliable, with sizes between $0.051$ and $0.057$. In this case, the other three calibrations are obtained by exchanging the roles of $p$ and $\nu$. In particular, the Bartlett correction is then the main term of the approximation of \citet{srivastava2006}, and it is useful only if $p$ is much larger than $n$. His second order term leads to a clear improvement, but it does not solve the problem completely, since the size of the resulting test is still $0.30$ for $(p,n)=(50,40)$ (see Section~\ref{sec:suplargep} of the supplementary material).

\subsection{Power and integrated type II error for a single sample}\label{sec:one-sim}

\begin{figure}[!t]
\centering
\includegraphics[width=\textwidth]{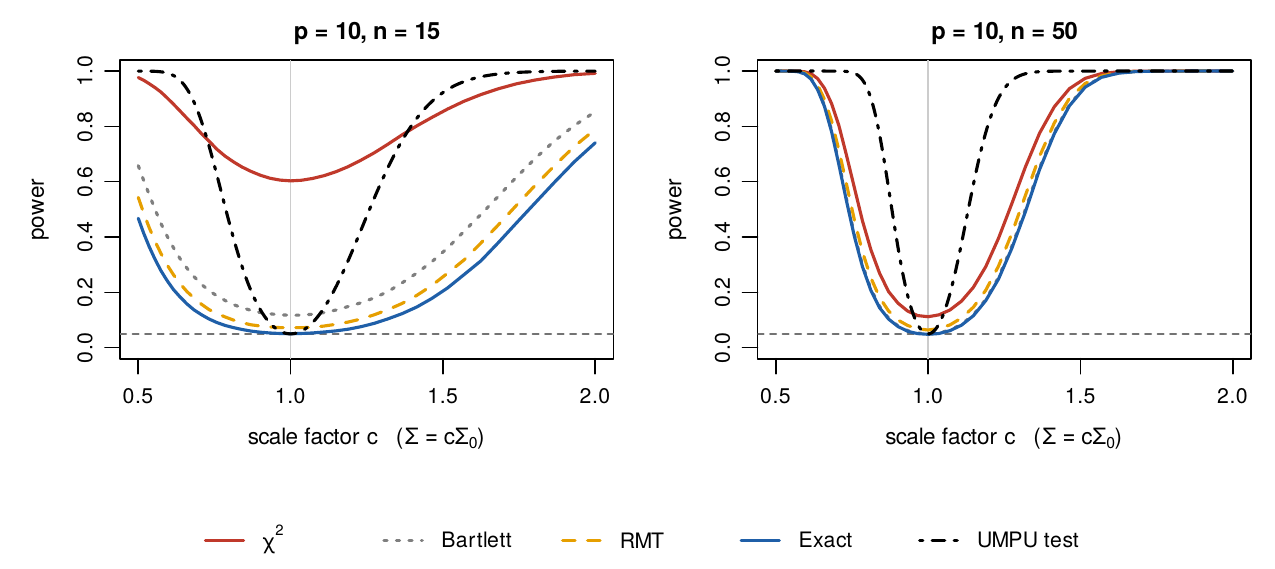}
\caption{Power of the one-sample tests at level $0.05$ for $p=10$, against the scale alternatives $\Sigma=c\Sigma_0$. $20{,}000$ replicates per point with common random numbers. The dash-dotted black line is the power of the UMPU test for these alternatives, which is computed exactly.}
\label{fig:power1}
\end{figure}

The power of the one-sample tests for $p=10$ against the scale alternatives $\Sigma=c\Sigma_0$, with $c>0$, is depicted in Figure~\ref{fig:power1}. Before examining this graph it is important to notice that all the methods are based on the same statistic, so they differ only in the critical value. Hence, the higher curves of the $\chi^2$, Bartlett and RMT methods are not due to a better ability to detect the alternative, but to their inflated size, and all of them would coincide with the curve of the exact test after size adjustment. Besides, the power of the exact test attains its minimum, approximately equal to $\alpha$, at $c=1$, as it corresponds to an unbiased test.

Although there is no UMPU test of $H_0$ for $p\ge2$, it can be shown that such a test does exist if only the scale alternatives are considered. It is based on the statistic $\tr(\Sigma_0^{-1}A)$, which has a $\chi^2_{\nu p}$ distribution under $H_0$, and its critical values are those of the UMPU test for a single variance with $\nu p$ degrees of freedom (see the proof of Proposition~\ref{prop:umpu} in the supplementary material). This statistic depends on $A$ only through the eigenvalues of $\Sigma_0^{-1}A$, so the modified LRT is not uniformly most powerful either among the unbiased tests with this invariance property.

The power of this UMPU test is represented by the dash-dotted black line in Figure~\ref{fig:power1}. It is the maximum power that can be attained by an unbiased test for these alternatives, so the difference with the power of the exact LRT is the price to be paid for not knowing the type of departure from $H_0$. This price is considerable, especially for small sample sizes. For instance, for $\Sigma=1.25\,\Sigma_0$ the maximum power is $0.48$ for $n=15$ and $0.94$ for $n=50$, whereas the power of the exact LRT is $0.08$ and $0.30$, respectively.

We also compared the exact LRT with the test of \citet{gupta2014}, which is based on the maximum of $p$ statistics computed from the columns of $A$. Its critical value is obtained by simulation, and it depends on $\Sigma_0$ because the test is not affine invariant. The details are given in Section~\ref{sec:gb} of the supplementary material, where it is shown that the two tests are complementary. For $p=10$ and $n=60$, if there is a single nonzero correlation and it equals $0.5$, the power of their test is $0.60$, and that of the exact LRT is $0.40$. In contrast, for scale alternatives with $c\approx1.5$ these values are $0.48$ and $0.98$, respectively. Therefore, the test of Gupta and Bodnar is to be preferred if the deviations from the null hypothesis are expected to appear only in a few correlations, and the modified LRT if there is no information about the type of alternative or if the variances may also change.

The previous comparisons depend on the type of alternative, whereas the integrated type II error is a global measure of performance. However, its numerical values are difficult to interpret, since they refer to volumes in a space of dimension $p(p+1)/2$ and their order of magnitude changes drastically with $p$ and $n$. For this reason, it is preferable to express them in terms of the number of observations. Precisely, the \emph{equivalent sample size} of a test of level $\alpha$ based on $n$ observations is defined as the sample size $n'\le n$ for which the modified LRT of the same level has the same integrated type II error. Thus, the difference $n-n'$ is the number of observations that are lost if the former test is used instead of the modified LRT, in the spirit of the deficiency of \citet{hodges1970}; here, $n'$ is treated as a continuous variable, by allowing for noninteger degrees of freedom in Proposition~\ref{prop:exact}.

\begin{table}[!t]
\centering\small
\caption{Equivalent sample size of the one-sample tests of exact level $0.05$; that is, sample size for which the modified LRT has the same integrated type II error. The test in the third row is the one derived from the Lebesgue measure (Section~\ref{sec:one}). For the last two tests the integrated type II error is infinite, as it happens with any test based on $p$ observations, so their equivalent sample size is $p$.}
\label{tab:equiv}
\input{tab_equivalent_n.tex}
\end{table}

The integrated type II error of any of the tests $\phi_m$ can be computed exactly. By Theorem~\ref{thm:integrated}, it is the Haar measure of the set $\{Y\in\Spd:\tr(Y)-m\log|Y|\le k\}$, where $k$ is the critical value of $\phi_m$. If $m>p-1$ and $T=\tr(Q)-m\log|Q|$ for $Q\sim\W_p(m,I_p)$, then the density of $Q$ with respect to the Haar measure is $c_{p,m}^{-1}e^{-T/2}$, where $c_{p,m}$ is the normalizing constant of this Wishart distribution, so the measure of that set equals $c_{p,m}\E\{e^{T/2}\,1(T\le k)\}$, and it is obtained from the distribution function of $T$, which is computed as in Section~\ref{sec:exact}.

The resulting equivalent sample sizes are shown in Table~\ref{tab:equiv}. The ordinary LRT is almost as good as the modified one, with a loss of less than one quarter of an observation in all the cases. In contrast, the use of the Lebesgue measure has a noticeable cost. For $p=10$ and $n=25$, the resulting test is equivalent to a modified LRT with only $21.6$ observations. The most powerful unbiased tests for particular alternatives, such as the tests $\phi_a$ of Proposition~\ref{prop:umpu} and the UMPU test in Figure~\ref{fig:power1}, have an infinite integrated type II error, for the reason explained in Section~\ref{sec:integrated}. The same is true for the test of Gupta and Bodnar, by Lemma~\ref{lem:haar}(iv) and Theorem~\ref{thm:integrated}, since its statistic is proportional to the scale of $A$, which also implies that it is biased. From this global point of view, these tests are not better than a test based on only $p$ observations, for which the sample covariance matrix is singular.

The $\chi^2$, Bartlett and RMT methods are not included in Table~\ref{tab:equiv} because they are based on the same statistic as the exact test. Hence, their equivalent sample size is $n$ if they are compared with the modified LRT of the same actual size, and the only difference between them is how far this size is from the nominal level, which was already shown in Table~\ref{tab:size}.

\subsection{Power for more variables than degrees of freedom}\label{sec:simlargep}

\begin{figure}[!htbp]
\centering
\includegraphics[width=\textwidth]{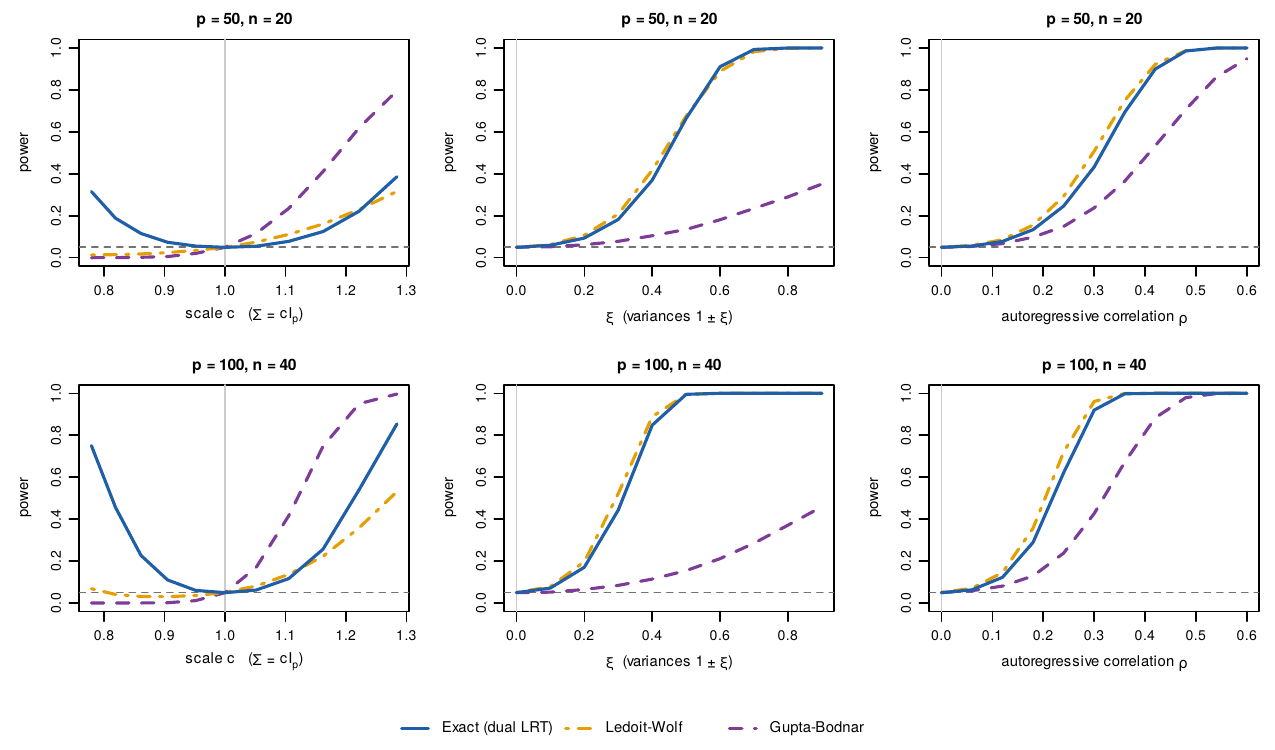}
\caption{Power for $H_0:\Sigma=I_p$ at level $0.05$ when $p\ge n$: exact test $\widetilde\phi_p$, test of \citet{ledoit2002} and test of \citet{gupta2014}, all of them with exact critical values. Left: scale alternatives. Center: half of the variances equal to $1+\xi$ and half equal to $1-\xi$. Right: autoregressive correlation. $10{,}000$ replicates per point with common random numbers.}
\label{fig:largep}
\end{figure}

For the case $p\ge n$, the power of $\widetilde\phi_p$ was compared with those of the test of \citet{gupta2014} and the test of \citet{ledoit2002}, denoted LW, using exact critical values for the three of them (obtained by simulation for the last two), so that the differences are not due to the calibration. The results are shown in Figure~\ref{fig:largep}. The most remarkable feature is found for the scale alternatives in the first column. The power of the LW test falls below the nominal level for $c<1$, and it can be as small as $0.01$ for $p=50$ and $n=20$, so this test is not unbiased in finite samples. As expected from Theorem~\ref{thm:dual}, this does not happen for $\widetilde\phi_p$, whose power is $0.32$ in that case. The test of Gupta and Bodnar is not able to detect these alternatives either, but it is the most powerful one for $c>1$.

The second column corresponds to diagonal matrices with half of the variances equal to $1+\xi$ and the other half equal to $1-\xi$, and the third one to autoregressive correlation matrices, with entries $\rho^{|i-j|}$. In both cases the trace of $\Sigma$ does not change, and the LW test is slightly more powerful than $\widetilde\phi_p$. For instance, for $\rho=0.3$, $p=50$ and $n=20$ their powers are $0.51$ and $0.43$, respectively, and both are clearly superior to the test of Gupta and Bodnar, with power $0.24$. In conclusion, no test is uniformly better than the others, but $\widetilde\phi_p$ is the only one that is protected against having a power smaller than its level. In this case the integrated type II error is of no help to compare the tests. If $\nu<p$ the data do not provide any information about $\Sigma$ in the directions that are orthogonal to the sample, so the integral is infinite for any test whose acceptance region has positive probability.

\section{Application to real data}\label{sec:example}

To illustrate the results for two samples, we consider the data of \citet{airoldi1995} on the skulls of two species of voles, \emph{Microtus multiplex} and \emph{M.~subterraneus}, which are difficult to distinguish by their cranial morphology. The data contain $p=8$ skull measurements, and here we use the $n_1=43$ and $n_2=46$ specimens, respectively, whose species was identified by chromosomal analysis. To classify the rest of the specimens, \citet{airoldi1995} constructed linear discriminant functions under the assumption that the covariance matrices of the two species are equal. Our goal here is to study whether this assumption is supported by the data.

The test of \citet{henze1990} does not reject the normality of either of the two samples, with $p$-values $0.85$ and $0.25$. The skewness measure of \citet{mardia1970} is significant for \emph{M.~subterraneus}, with a $p$-value of $0.02$, but this is due to a single specimen with an unusually wide rostrum. Without it the $p$-value is $0.72$, and all the conclusions below remain the same.

The exact $p$-value of the modified LRT for $H_0:\Sigma_1=\Sigma_2$ is $0.0027$, so there is clear evidence that the covariance matrices are different. With Box's correction the $p$-value is nearly the same, $0.0025$, but the $\chi^2$ approximation and the CLT method yield $0.0004$ and $0.0002$, which are about $6$ and $13$ times smaller than the exact one. The equality is also rejected if we consider only the two variables in the bivariate analysis of \citet{airoldi1995}, the lengths of the first molar and of the incisive foramen, with an exact $p$-value of about $10^{-5}$.

Once the equality is rejected, the confidence region for $\Delta$ is useful to find out how the two matrices differ. On the one hand, $\mathcal D_{0.95}(A_1,A_2)$ does not contain any multiple of the identity matrix, so the covariance matrices are not even proportional. On the other hand, it does contain some diagonal matrices $D=\mathrm{diag}(d_1,\dots,d_p)$. These matrices have a simple interpretation, since $\Sigma_1=D\Sigma_2D$ means that the correlation matrix is the same for both species, and that $d_i$ is the ratio of the standard deviations of the $i$-th variable. Hence, the data are compatible with a common correlation matrix, and with differences only in the scale of the variables. The largest $p$-value for the hypotheses $\Delta=cI_p$ is $0.009$, whereas for the hypotheses $\Delta=D$ it is $0.78$, and it is attained at a matrix that we denote by $\widehat D=\mathrm{diag}(\hat d_1,\dots,\hat d_p)$. Notice that all these conclusions are simultaneous, with confidence level $0.95$, because they are derived from the same region.

\begin{figure}[!t]
\centering
\includegraphics[width=\textwidth]{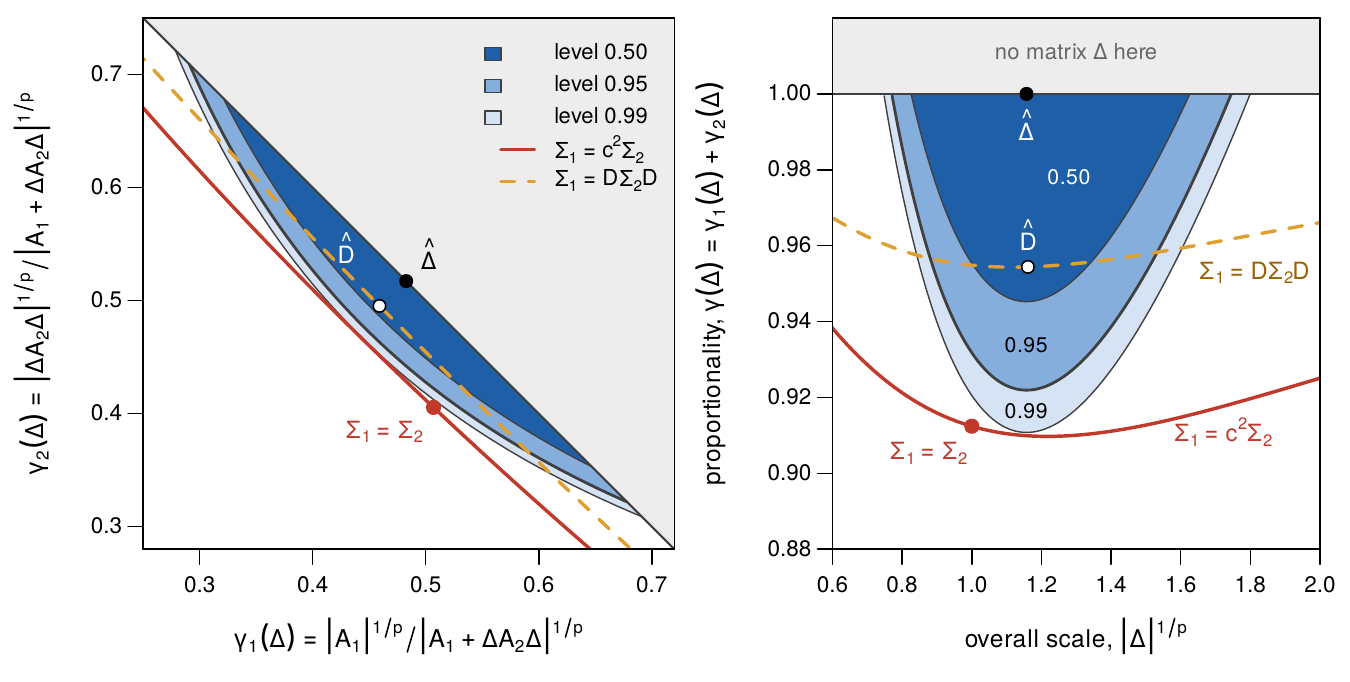}
\caption{Confidence regions for $\Delta$ of levels $0.50$, $0.95$ and $0.99$ for the vole data. Left: representation in terms of $\gamma_1(\Delta)$ and $\gamma_2(\Delta)$. Right: representation in terms of the overall scale $|\Delta|^{1/p}$ and the sum $\gamma(\Delta)=\gamma_1(\Delta)+\gamma_2(\Delta)$. The solid curve contains the multiples of the identity matrix, for which the covariance matrices are proportional, and the dashed one contains the diagonal matrix with the largest $p$-value for each value of $|\Delta|$. No matrix $\Delta$ corresponds to the points in the gray area.}
\label{fig:voles}
\end{figure}

The confidence region has dimension $p(p+1)/2=36$, but it can be visualized by means of the representation in Section~\ref{sec:tworegion}, which is shown in Figure~\ref{fig:voles} (left) for three confidence levels. The right panel contains a modified version that is easier to interpret. There, the horizontal axis is the overall scale $|\Delta|^{1/p}$, which determines the ratio between $\gamma_1(\Delta)$ and $\gamma_2(\Delta)$, and the vertical axis is their sum, $\gamma(\Delta)=\gamma_1(\Delta)+\gamma_2(\Delta)$, which measures how close $\Delta A_2\Delta$ is to being proportional to $A_1$. Both panels contain the same information, and the previous conclusions can be seen at a glance in either of them. The equality of the covariance matrices corresponds to a single point, for $\Delta=I_p$, and their proportionality to the solid curve, which lies outside the three regions. In contrast, the dashed curve, for the diagonal matrices with the largest $p$-values, crosses the region of level $0.50$, so a common correlation matrix is compatible with the data.

These graphics summarize the comparison of the two matrices, but they do not show which variables are responsible for the differences (see \citealp{friendly2020}, for other graphical methods to compare covariance matrices). In this respect, the largest and the smallest elements of $\widehat D$ are those of the length of the first molar, $1.73$, and the length of the skull, $0.80$. These two variables also have the largest and the smallest ratios between the sample standard deviations: the variability of the length of the skull is nearly the same in both species, whereas the standard deviation of the length of the first molar in \emph{M.~multiplex} is about twice that in \emph{M.~subterraneus}.

The specimen of \emph{M.~multiplex} with the longest first molar has some influence on these results. Without it, the $p$-values for equality and proportionality are $0.014$ and $0.033$, so the conclusions at level $0.05$ are the same, although the evidence is weaker.

A further application, to the comparison of the covariance matrices of five populations of possums, is given in Section~\ref{sec:possums} of the supplementary material.

\section{Discussion}\label{sec:disc}

The modified LRT for covariance matrices is usually motivated as a small correction to achieve unbiasedness. In this paper we have shown that it can also be obtained from a geometric principle, as the procedure that arises when the size of a region is measured with the Haar measure. The two main ingredients for the one-sample problem were already available: the confidence regions with smallest expected measure are due to \citet{hooper1982}, and the characterization of the unbiased test within its natural family is due to \citet{sugiura1968} and \citet{dasgupta1973}.

Our contribution consists of connecting them, showing that the resulting test also minimizes the integrated type II error, which is the natural replacement for the UMPU property since the latter cannot be attained for $p\ge2$, and extending this point of view to the comparison of several covariance matrices and to the case where the dimension is larger than the degrees of freedom, for which we have shown that the test proposed by \citet{srivastava2006} is unbiased. When this is combined with exact critical values, which can be computed at a very low cost, the result for a single sample is an unbiased test with exact level for any values of $p$ and $n$.

The case $p\ge n$ has been treated here only for a single sample, through the duality between the dimension and the degrees of freedom. An advantage of this approach is that unbiasedness, which seems difficult to establish for other tests that are applicable in this setting \citep{ledoit2002}, follows in a natural way. For several samples the situation is less clear, since the matrices $A_1,\dots,A_k$ may be singular even if their sum is not, and it would be of great interest to study whether a similar duality can be exploited there.

Another question is whether the same principle is valid for other classical tests. The most immediate one is the test of \citet{mauchly1940} for sphericity; that is, for the null hypothesis that $\Sigma$ is proportional to a given matrix. There, the parameter of interest is the shape matrix $\Sigma/|\Sigma|^{1/p}$, and the measure $\eta$ in Lemma~\ref{lem:haar}(iv) is a natural choice to define the volume of a set of matrices with unit determinant. This problem is left open here, but we presume that it could be tackled with the same tools, including the case where the dimension exceeds the degrees of freedom, for which \citet{srivastava2006} also proposed an adapted test.

It must also be stressed that all the methods considered here rely heavily on normality. For other distributions, the sizes of the considered tests may differ significantly from their nominal levels (see Section~\ref{sec:robust} of the supplementary material). This lack of robustness of the normal theory tests for covariance matrices is well known, and it cannot be amended by any calibration that relies on normality. Therefore, we recommend the use of the exact calibration only when the assumption of normality is reasonable.

Even for normal data, other exact tests may be more powerful for some specific alternatives. This is especially relevant for large $p$ if the covariance matrices are expected to differ only in a few entries, since invariant tests are not designed to take advantage of sparsity, unlike tests such as that of \citet{cai2013}. Without normality, it would be necessary to resort to robust or permutation-based tests, or to asymptotic procedures that do not assume a parametric model, such as those of \citet{chen2010}. How to adapt the ideas in this paper to that context is a further interesting challenge.

\section*{Acknowledgments}

Enlightening conversations with Professor Jos\'e R. Berrendero about the topic of this paper are greatly appreciated. This research was partially supported by grant PID2023-148081NB-I00 from the Spanish Ministerio de Ciencia, Innovaci\'on y Universidades.

\section*{Data and code availability}

All the methods were implemented in \textsf{R} (version 4.3.3), without the need for any additional package. The code to reproduce all the numerical results, tables and figures, including the random seeds, is provided in the ancillary files of this paper, together with the vole and possum data, which were taken from the \textsf{R} packages \texttt{Flury} \citep[archived on CRAN]{flury2012} and \texttt{DAAG} \citep{daag2025}, respectively.

\section*{Declaration on the use of generative AI}

During the preparation of this work the author used Claude (Anthropic) to explore the literature, to check and extend the theoretical results of an initial draft, and to carry out the numerical study. The author reviewed and edited the content as needed and takes full responsibility for the content of the paper.

\bibliographystyle{apalike}
\bibliography{references}

\clearpage

\hypersetup{pageanchor=false}
\setcounter{page}{1}
\setcounter{section}{0}
\setcounter{table}{0}
\setcounter{figure}{0}
\setcounter{equation}{0}
\setcounter{lemma}{0}
\setcounter{footnote}{0}
\renewcommand{\thesection}{S\arabic{section}}
\renewcommand{\thetable}{S\arabic{table}}
\renewcommand{\thefigure}{S\arabic{figure}}
\renewcommand{\theequation}{S\arabic{equation}}
\renewcommand{\thelemma}{S\arabic{lemma}}
\renewcommand{\theHsection}{S\arabic{section}}
\renewcommand{\theHtable}{S\arabic{table}}
\renewcommand{\theHfigure}{S\arabic{figure}}
\renewcommand{\theHequation}{S\arabic{equation}}
\renewcommand{\theHlemma}{S\arabic{lemma}}

\pdfbookmark[0]{Supplementary material}{supplement}
\begin{center}
{\LARGE Supplementary material for\\ ``Exact optimal inference for normal covariance matrices''\par}
\vskip 1.5em
{\large Jos\'e E. Chac\'on\par}
\end{center}
\vskip 1em

This document contains the proofs of the results in the paper, the numerical results that are not included in the paper, and an application to the comparison of several populations of possums. The notation is that of the paper, and the results, equations and sections whose number does not begin with S are those of the paper. The references are also listed there.

\section{Proofs}\label{sec:proofs}

The proof of Theorem~\ref{thm:unbiased} can be found in \citet{nagao1967}, \citet{sugiura1968}, \citet{dasgupta1969} and \citet{dasgupta1973}. Here we show the remaining results. We write $\etr(Y)=\exp(\tr Y)$ and, for a nonsingular matrix $C$, $|C|$ denotes the absolute value of its determinant. As in Section~\ref{sec:k}, $\eig(Y)$ denotes the ordered eigenvalues of $Y$.

\subsection{Proofs of the results in Section~\ref{sec:one-sample} of the paper}

\begin{proof}[Proof of Lemma~\ref{lem:haar}]
(i) If $Y$ is positive definite and $C$ is nonsingular then $CYC^\top$ is also positive definite, so the map is a bijection of $\Spd$, with inverse $Y\mapsto C^{-1}Y(C^{-1})^\top$. Its Jacobian is $|C|^{p+1}$ \citep[Theorem~2.1.6]{muirhead1982}, and $|CYC^\top|^{-(p+1)/2}=|C|^{-(p+1)}|Y|^{-(p+1)/2}$, so the factors that depend on $C$ cancel and $\Haar$ is preserved.

(ii) The Jacobian of $Y\mapsto Y^{-1}$ is $|Y|^{-(p+1)}$ \citep[Theorem~2.1.8]{muirhead1982}, and $|Y^{-1}|^{-(p+1)/2}\,|Y|^{-(p+1)}=|Y|^{-(p+1)/2}$, so $\Haar$ is preserved.

(iii) The density of $\Haar$ is continuous, so it is bounded on every compact set $R\subset\Spd$, and hence $\Haar(R)<\infty$. On the other hand, the sets $E_j=\{Y\in\Spd:e^{j}\le|Y|<e^{j+1}\}$, $j\in\mathbb Z$, are disjoint, and they have positive measure because their interior is not empty. Moreover, $E_{j+1}$ is the image of $E_j$ by the map in (i) with $C=e^{1/(2p)}I_p$, which multiplies the determinant by $e$, so all of these sets have the same measure. Therefore, $\Haar(\Spd)=\infty$.

(iv) Let $B\subset\mathcal P_1$ be a Borel set with compact closure and, for any Borel set $I\subset(0,\infty)$, let $\lambda_B(I)=\Haar\{tV:t\in I,\,V\in B\}$. This is a measure on $(0,\infty)$, which is finite for compact sets by (iii), and it is invariant under multiplication by any $c>0$, by (i) with $C=c^{1/2}I_p$. In the logarithmic scale, it becomes a measure on $\R$ which is invariant under translations and finite for compact sets, so it is a multiple of the Lebesgue measure. That is, $\dd\lambda_B(t)=\eta(B)\,\dd t/t$ for some constant $\eta(B)\ge0$, and by taking $I=[1,e)$ it follows that
\[
\eta(B)=\Haar\{tV:1\le t<e,\,V\in B\}.
\]
This expression defines a measure $\eta$ on the Borel subsets of $\mathcal P_1$. Thus, $\Haar$ and the product measure $\dd t/t\,\times\,\dd\eta(V)$ coincide on all the sets of the form $\{tV:t\in I,\,V\in B\}$, where $I$ is a compact interval and $B$ has compact closure. The class of these sets is closed under intersections and generates the Borel sets of $\Spd$, and $\Spd$ is the union of an increasing sequence of them, all with finite measure, so the two measures are equal. Finally, $\eta$ is unique because the previous expression for $\eta(B)$ is a consequence of the decomposition.
\end{proof}

We will make use of the fact that, among all the sets with a given probability content, the highest density region (HDR) is the one with minimum measure. This is just a version of the Neyman--Pearson lemma, and it is stated here in the form that will be needed below.

\begin{lemma}\label{lem:hdr}
	Let $f$ be a probability density with respect to a $\sigma$-finite measure $\Lambda$, such that $\Lambda\{f=t\}=0$ for all $t>0$. Given $\alpha\in(0,1)$, there exists $t>0$ such that the set $R_t=\{f\ge t\}$ has probability $1-\alpha$, and any measurable function $\psi$ with values in $[0,1]$ and such that $\int\psi f\,\dd\Lambda\ge1-\alpha$ satisfies $\int\psi\,\dd\Lambda\ge\Lambda(R_t)$, with equality if and only if $\psi$ is the indicator function of $R_t$, up to $\Lambda$-null sets.
\end{lemma}

\begin{proof}[Proof of Lemma~\ref{lem:hdr}]
	Let $Y$ be a random element with density $f$. The variable $f(Y)$ is positive with probability one, and $\Prob\{f(Y)=t\}=t\,\Lambda\{f=t\}=0$ for all $t>0$, so its distribution is continuous. Hence, there exists $t>0$ such that $\Prob\{f(Y)\ge t\}=1-\alpha$; that is, such that $R_t$ has probability $1-\alpha$. Notice that $1\ge\int_{R_t}f\,\dd\Lambda\ge t\,\Lambda(R_t)$, so $\Lambda(R_t)\le1/t<\infty$. If $\int\psi\,\dd\Lambda=\infty$ there is nothing to prove, so we can assume that this integral is finite. Then,
	\[
	\int\psi\,\dd\Lambda-\Lambda(R_t)=\int(\psi-1_{R_t})\Bigl(1-\frac{f}{t}\Bigr)\dd\Lambda+\frac1t\int(\psi-1_{R_t})f\,\dd\Lambda .
	\]
	The first integrand is nonnegative everywhere, because $\psi-1_{R_t}\le0$ and $1-f/t\le0$ in $R_t$, whereas $\psi-1_{R_t}\ge0$ and $1-f/t>0$ in its complement. The second integral equals $\int\psi f\,\dd\Lambda-(1-\alpha)\ge0$. This proves the inequality. If there is equality then the first integral is zero, so $(\psi-1_{R_t})(1-f/t)=0$ almost everywhere, and $\psi=1_{R_t}$ almost everywhere because $\Lambda\{f=t\}=0$. The converse is immediate.
\end{proof}

In the remaining proofs, Lemma~\ref{lem:hdr} is always applied to a measure $\Lambda$ that has a density with respect to the Haar measure, or to a product of Haar measures, so we only need to check that the level sets of $f$ have zero Lebesgue measure. In all the cases below, up to an additive constant $\log f$ is a linear combination of functions of the form $\log|Y|$ and $\tr(KY)$, with $K\in\Spd$, or $\log|U_j|$ and $\log|I_p+\sum_jU_j|$ if $f$ depends on several matrices. Since the determinant is a polynomial in the entries of the matrix, $\log f$ is a real analytic function on $\Spd$, or on a product of copies of $\Spd$, which are connected open sets. Moreover, it is not constant, because the trace, or the determinant of $I_p+\sum_jU_j$, is always present. The level sets of such a function have zero Lebesgue measure \citep{mityagin2020}.

\begin{proof}[Proof of Theorem~\ref{thm:hooper}]
First, we describe the affine-equivariant regions. By definition, a region is affine-equivariant if the fact that $\Sigma$ belongs to $\mathcal C(A)$ is not altered by the transformations $(\Sigma,A)\mapsto(C\Sigma C^\top,CAC^\top)$, with $C\in\GL(p)$, and the ordered eigenvalues of $\Sigma^{-1}A$ are a maximal invariant for them \citep[Theorem~8.2.2]{muirhead1982}. That is, the affine-equivariant regions are those of the form $\mathcal C(A)=\{\Sigma\in\Spd:\eig(\Sigma^{-1}A)\in S\}$ for some set $S$ \citep[see also][Section~6.2]{hooper1982}. For any of these regions, let us write $R_S=\{Y\in\Spd:\eig(Y)\in S\}$.

Next, we compute the measure of the region. The measure~\eqref{eq:measures} equals $|\Sigma|^{\kappa/2}\,\dd\Haar(\Sigma)$. Let us make the change of variable $Y=A^{1/2}\Sigma^{-1}A^{1/2}$, which preserves $\Haar$ by parts (i) and (ii) of Lemma~\ref{lem:haar}. The matrix $Y$ has the same eigenvalues as $\Sigma^{-1}A$, so $\Sigma\in\mathcal C(A)$ if and only if $Y\in R_S$, and $|\Sigma|=|A|/|Y|$. Therefore, the measure of the region is
\[
|A|^{\kappa/2}\int_{R_S}|Y|^{-\kappa/2}\,\dd\Haar(Y),
\]
where the integral does not depend on $A$. In particular, for $\kappa=0$ this shows that the Haar volume of the region is the same for almost every $A$.

On the other hand, we can write $A=\Sigma^{1/2}Q\Sigma^{1/2}$ with $Q\sim\W_p(\nu,I_p)$ \citep[Theorem~3.2.5]{muirhead1982}. Then $\Sigma^{-1}A=\Sigma^{-1/2}Q\Sigma^{1/2}$ has the same eigenvalues as $Q$, so the coverage probability of the region is $\Prob(Q\in R_S)$. The density of $Q$ with respect to the Lebesgue measure is proportional to $|Y|^{(\nu-p-1)/2}\etr(-Y/2)$ \citep[Theorem~3.2.1]{muirhead1982}. Since $|Y|^{-\kappa/2}\,\dd\Haar(Y)=|Y|^{-(\kappa+p+1)/2}\,\dd Y$, its density with respect to this measure is proportional to $|Y|^{(\nu+\kappa)/2}\etr(-Y/2)$, and $-2$ times the logarithm of this function is $\tr(Y)-(\nu+\kappa)\log|Y|$. Hence, by Lemma~\ref{lem:hdr}, among all the sets $R_S$ with $\Prob(Q\in R_S)\ge1-\alpha$ the integral is minimum for the HDR $\{Y:\tr(Y)-(\nu+\kappa)\log|Y|\le k_{\alpha,\kappa}\}$, which is indeed one of the sets $R_S$ because it is defined in terms of the eigenvalues of $Y$. Finally, since $\tr(Y)=\tr(\Sigma^{-1}A)$ and $|Y|=|\Sigma^{-1}A|$ for $Y=A^{1/2}\Sigma^{-1}A^{1/2}$, the corresponding region is $\mathcal C^{(\kappa)}_{1-\alpha}(A)$.
\end{proof}

\begin{proof}[Proof of Proposition~\ref{prop:reference}]
From the definition of $\mathcal C^{(\kappa)}_{1-\alpha}(A)$ in Theorem~\ref{thm:hooper}, $\Sigma_0$ does not belong to this region if and only if $T_{\nu+\kappa}>k_{\alpha,\kappa}$. Under $H_0$ we have $\Sigma_0^{-1/2}A\Sigma_0^{-1/2}\sim\W_p(\nu,I_p)$, and this matrix has the same trace and determinant as $\Sigma_0^{-1}A$, so $T_{\nu+\kappa}$ has the same distribution as $\tr(Q)-(\nu+\kappa)\log|Q|$ for $Q\sim\W_p(\nu,I_p)$. Therefore, $k_{\alpha,\kappa}$ is the critical value of $\phi_{\nu+\kappa}$. By Theorem~\ref{thm:unbiased} with $m=\nu+\kappa$, this test is unbiased if and only if $\nu+\kappa=\nu$; that is, if and only if $\kappa=0$. In that case, the statistic~\eqref{eq:lrt1} equals $T_\nu+\nu p(\log\nu-1)$, so the test is the modified LRT with critical value $k_\alpha+\nu p(\log\nu-1)$.
\end{proof}

\begin{proof}[Proof of Proposition~\ref{prop:umpu}]
The variables $a^\top X_1,\dots,a^\top X_n$ are a sample from a univariate normal distribution with variance $a^\top\Sigma a$, and their unscaled sample variance is $a^\top Aa$. The UMPU test for the hypothesis that this variance equals $a^\top\Sigma_0a$ accepts it if $V=a^\top Aa/(a^\top\Sigma_0a)$ belongs to a certain interval \citep[Section~5.2]{lehmann2022}. The conditions that determine its endpoints are given in \citet[Example~4.2.2]{lehmann2022}, here with $\nu$ degrees of freedom, and they are exactly those that define $c_1$ and $c_2$ in Section~\ref{sec:mhv}, so this test is $\phi_a$. In consequence, the power of $\phi_a$ equals $\alpha$ if $a^\top\Sigma a=a^\top\Sigma_0a$, and it is not smaller than $\alpha$ otherwise. Hence, $\phi_a$ is an unbiased test of $H_0:\Sigma=\Sigma_0$.

For $\Sigma$ as in~\eqref{eq:projalt}, the Sherman--Morrison formula yields $\Sigma^{-1}=\Sigma_0^{-1}-\xi aa^\top/(a^\top\Sigma_0a)$, with $\xi=c\,a^\top\Sigma_0a/(1+c\,a^\top\Sigma_0a)$. When $c$ varies, $\xi$ takes any value in $(-\infty,1)$, and the null hypothesis corresponds to $\xi=0$. Let us denote $\theta=\Sigma^{-1}\mu$. Since
\[
\sum_{i=1}^n(X_i-\mu)^\top\Sigma^{-1}(X_i-\mu)=\tr\{\Sigma^{-1}(A+n\bar X\bar X^\top)\}-2n\,\theta^\top\bar X+n\mu^\top\Sigma^{-1}\mu,
\]
the density of the data equals $\exp(\xi U+n\,\theta^\top\bar X)$, with $U=a^\top(A+n\bar X\bar X^\top)a/(2a^\top\Sigma_0a)$, multiplied by a factor that does not depend on the data and by the factor $\etr\{-\Sigma_0^{-1}(A+n\bar X\bar X^\top)/2\}$, which does not depend on the parameters. This is an exponential family whose natural parameters, $\xi$ and $n\theta$, take any value in $(-\infty,1)\times\R^p$, which is a convex open set. Within this family, $H_0$ is the hypothesis $\xi=0$, and $n\theta$ is a nuisance parameter whose corresponding statistic is $\bar X$. For a fixed value of $\bar X$, the variable $V=2U-n(a^\top\bar X)^2/(a^\top\Sigma_0a)$ is an increasing linear function of $U$, and it is independent of $\bar X$. Then, Theorem~5.1.1 of \citet{lehmann2022} shows that there exists a UMPU test of $\xi=0$ against $\xi\neq0$, which rejects when $V$ does not belong to an interval, and that the endpoints of this interval are determined by the conditions $\E_0(\phi)=\alpha$ and $\E_0(\phi V)=\alpha\E_0(V)$, where $\E_0$ denotes the expectation under $H_0$. Since $V\sim\chi^2_\nu$ under $H_0$, these are the conditions of the univariate problem, so the UMPU test is $\phi_a$.

Let now $\phi$ be any unbiased test of level $\alpha$ of $H_0:\Sigma=\Sigma_0$. It is also unbiased if only the alternatives~\eqref{eq:projalt} are considered, so its power against any of them is not greater than that of $\phi_a$. Moreover, if both tests have the same power for all these alternatives then $\E(\phi\mid U,\bar X)-\phi_a$, which is a function of the sufficient statistic $(U,\bar X)$, has zero expectation for every $\xi\neq0$ and $\theta\in\R^p$. Since the distributions of this statistic for $\xi\neq0$ form a complete family \citep[Theorem~4.3.1]{lehmann2022}, it follows that $\E(\phi\mid U,\bar X)=\phi_a$ almost surely, and this implies that $\phi=\phi_a$ almost surely, because $0\le\phi\le1$ and $\phi_a$ only takes the values $0$ and $1$. Therefore, $\phi_a$ is the only uniformly most powerful test, up to null sets, among the unbiased tests.

If there existed a UMPU test of $H_0$, by this uniqueness property it would coincide with $\phi_a$ for every $a$. However, for $p\ge2$ the tests $\phi_a$ and $\phi_b$ for two linearly independent vectors $a$ and $b$ are different. To see this, let $C$ be a nonsingular matrix whose first two rows are $a^\top$ and $b^\top$. Then, $a^\top Aa$ and $b^\top Ab$ are the first two diagonal elements of $CAC^\top$, which can be any matrix in $\Spd$, so the pair $(a^\top Aa,b^\top Ab)$ can take any value in $(0,\infty)^2$. In consequence, the set of matrices $A$ for which $\phi_a$ rejects $H_0$ and $\phi_b$ does not contains a nonempty open set, and its probability is positive because the density of $A$ is positive.

For the scale alternatives $\Sigma=c\Sigma_0$ in Section~\ref{sec:one-sim} we have $\Sigma^{-1}=(1-\xi)\Sigma_0^{-1}$ with $\xi=1-1/c$, so the same reasoning can be applied with $U=\tr\{\Sigma_0^{-1}(A+n\bar X\bar X^\top)\}/2$ and $V=\tr(\Sigma_0^{-1}A)=2U-n\bar X^\top\Sigma_0^{-1}\bar X$. Under $H_0$ we have $V\sim\chi^2_{\nu p}$ \citep[Theorem~3.2.20]{muirhead1982}, so the UMPU test for these alternatives rejects $H_0$ if $V\notin[c_1,c_2]$, with $\nu$ replaced with $\nu p$ in the definition of $c_1$ and $c_2$. It only remains to show that this test is unbiased for any other $\Sigma\neq\Sigma_0$. As shown in the proof of Proposition~\ref{prop:exact} below, $V$ has the same distribution as $\sum_{i=1}^pd_iC_i$, where $d_1,\dots,d_p$ are the eigenvalues of $\Sigma_0^{-1}\Sigma$ and the $C_i\sim\chi^2_\nu$ are independent. Let us write this sum as $SR$, where $R=\sum_iC_i\sim\chi^2_{\nu p}$ and $S=\sum_id_iC_i/R$. The proportions $C_i/R$ are independent of $R$, by Basu's theorem \citep[Theorem~5.1.2]{lehmann2022}, because if the variables $C_i$ are multiplied by a common scale parameter then $R$ is complete and sufficient for this parameter, whereas the distribution of the proportions does not depend on it. Hence, $S$ and $R$ are independent. Given $S$, the probability that $SR\notin[c_1,c_2]$ is the power of the univariate UMPU test, with $\nu p$ degrees of freedom, when the variance is $S$ times the one of the null hypothesis, so it is not smaller than $\alpha$. By taking expectations, the same is true for the power of the test.
\end{proof}

\begin{proof}[Proof of Theorem~\ref{thm:integrated}]
From the density of the Wishart distribution \citep[Theorem~3.2.1]{muirhead1982}, the density of $A$ with respect to $\Haar$ is $g_\Sigma(A)=c_{p,\nu}^{-1}|\Sigma^{-1}A|^{\nu/2}\etr(-\Sigma^{-1}A/2)$, with $c_{p,\nu}=2^{\nu p/2}\Gamma_p(\nu/2)$. For a fixed $A$, the map $\Sigma\mapsto Y=A^{1/2}\Sigma^{-1}A^{1/2}$ preserves $\Haar$ by parts (i) and (ii) of Lemma~\ref{lem:haar}, and $\Sigma^{-1}A$ has the same determinant and trace as $Y$. Hence,
\[
\int_{\Spd}g_\Sigma(A)\,\dd\Haar(\Sigma)=\int_{\Spd}c_{p,\nu}^{-1}|Y|^{\nu/2}\etr(-Y/2)\,\dd\Haar(Y)=1,
\]
because the last integrand is the density of the $\W_p(\nu,I_p)$ distribution with respect to $\Haar$. Then, by Tonelli's theorem,
\[
\int_{\Spd}\E_\Sigma\{1-\phi(A)\}\,\dd\Haar(\Sigma)=\int_{\Spd}\{1-\phi(A)\}\int_{\Spd}g_\Sigma(A)\,\dd\Haar(\Sigma)\,\dd\Haar(A)=\int_{\Spd}\{1-\phi(A)\}\,\dd\Haar(A).
\]
If the test is not randomized then $1-\phi$ is the indicator function of its acceptance region, so the last integral is the Haar measure of this region.

If the test has level $\alpha$ then $\int(1-\phi)g_{\Sigma_0}\,\dd\Haar\ge1-\alpha$, so we can apply Lemma~\ref{lem:hdr} with $\psi=1-\phi$, $f=g_{\Sigma_0}$ and $\Lambda=\Haar$. It follows that the minimum is attained when the acceptance region is the HDR of $g_{\Sigma_0}$. Since $-2\log g_{\Sigma_0}(A)$ equals $\tr(\Sigma_0^{-1}A)-\nu\log|\Sigma_0^{-1}A|$ plus a constant, this HDR is $\{A:\tr(\Sigma_0^{-1}A)-\nu\log|\Sigma_0^{-1}A|\le k_\alpha\}$, which is the acceptance region of the modified LRT with exact critical value. Finally, the map $A\mapsto\Sigma_0^{-1/2}A\Sigma_0^{-1/2}$ transforms this region into the set $\{Y:\tr(Y)-\nu\log|Y|\le k_\alpha\}$, and for a fixed $A$ the map $\Sigma\mapsto A^{1/2}\Sigma^{-1}A^{1/2}$ transforms $\caff(A)$ into the same set. Both maps preserve $\Haar$, so the minimum equals the Haar volume of $\caff(A)$.
\end{proof}

\begin{proof}[Proof of Proposition~\ref{prop:exact}]
By the Bartlett decomposition \citep[Theorem~3.2.14]{muirhead1982}, we can write $Q=UU^\top$ with $U=(u_{ij})$ lower triangular, $u_{ii}^2\sim\chi^2_{\nu-i+1}$ and $u_{ij}\sim\N(0,1)$ for $i>j$, all independent. Then $\tr(Q)=\sum_{i\ge j}u_{ij}^2$ and $|Q|=\prod_iu_{ii}^2$, so the representation in the statement is obtained with $C_i=u_{ii}^2$ and $D=\sum_{i>j}u_{ij}^2$, which is the sum of the squares of $p(p-1)/2$ independent standard normal variables.

For the characteristic function, if $C\sim\chi^2_k$ then
\begin{align*}
\E\{e^{\mathrm it(C-m\log C)}\}&=\frac{1}{2^{k/2}\Gamma(k/2)}\int_0^\infty x^{k/2-\mathrm imt-1}e^{-(1-2\mathrm it)x/2}\,\dd x\\
&=\frac{\Gamma(k/2-\mathrm imt)}{\Gamma(k/2)}\,2^{-\mathrm imt}(1-2\mathrm it)^{-(k/2-\mathrm imt)},
\end{align*}
by using the identity $\int_0^\infty x^{z-1}e^{-bx}\,\dd x=\Gamma(z)b^{-z}$, which is valid for complex $z$ and $b$ with positive real parts. The characteristic function of $D$ is $(1-2\mathrm it)^{-p(p-1)/4}$, and $\varphi(t)$ is the product of this function and those of the independent variables $C_i-m\log C_i$, with $k=k_i$.

Under the alternative, $\Sigma_0^{-1/2}A\Sigma_0^{-1/2}\sim\W_p(\nu,\Psi)$ with $\Psi=\Sigma_0^{-1/2}\Sigma\Sigma_0^{-1/2}$, which has the same eigenvalues as $\Sigma_0^{-1}\Sigma$. Let us write $\Psi=GLG^\top$, with $G$ orthogonal and $L=\mathrm{diag}(d_1,\dots,d_p)$. Then, $\Sigma_0^{-1/2}A\Sigma_0^{-1/2}$ has the same distribution as $GL^{1/2}QL^{1/2}G^\top$, whose trace is $\tr(LQ)=\sum_jd_jQ_{jj}$, where $Q_{jj}$ are the diagonal elements of $Q$, and whose determinant is $|L|\,|Q|=\prod_j(d_ju_{jj}^2)$. From the Bartlett decomposition, $Q_{jj}=u_{jj}^2+\sum_{i<j}u_{ji}^2=C_j+G_j$, with $G_j=\sum_{i<j}u_{ji}^2\sim\chi^2_{j-1}$, and all these variables are independent, so the last representation in the statement follows. In particular, $\tr(\Sigma_0^{-1}A)$ has the same distribution as $\sum_jd_j(C_j+G_j)$, where the variables $C_j+G_j\sim\chi^2_\nu$ are independent.
\end{proof}

\subsection{Proofs of the results in Section~\ref{sec:k} of the paper}

The following lemma provides the density that is needed in the proofs. Here, $M$ is the function defined in Section~\ref{sec:ksamples}. It is affine invariant, because $|CY_jC^\top|=|C|^2|Y_j|$ and $\nu=\sum_j\nu_j$, so the terms with $\log|C|^2$ cancel.

\begin{lemma}\label{lem:density}
Let $Q_1,\dots,Q_k$ be independent, with $Q_j\sim\W_p(\nu_j,I_p)$. The matrices $U_j=Q_1^{-1/2}Q_jQ_1^{-1/2}$, $j\in\{2,\dots,k\}$, have joint density with respect to the product Haar measure
\[
f^*(U_2,\dots,U_k)=\frac{\Gamma_p(\nu/2)}{\prod_{j=1}^k\Gamma_p(\nu_j/2)}\prod_{j=2}^k|U_j|^{\nu_j/2}\,\Bigl|I_p+\sum_{j=2}^kU_j\Bigr|^{-\nu/2}.
\]
Therefore, $-2\log f^*(U_2,\dots,U_k)$ equals $M(I_p,U_2,\dots,U_k)=M(Q_1,\dots,Q_k)$ plus a constant.
\end{lemma}

\begin{proof}
If $X\sim\N_p(0,I_p)$ is independent of $Q_1$ then, given $Q_1$, the distribution of $Q_1^{-1/2}X$ is $\N_p(0,Q_1^{-1})$. Hence, given $Q_1$ the matrices $U_j$ are independent with distributions $\W_p(\nu_j,Q_1^{-1})$, so their conditional densities with respect to the Lebesgue measure are
\[
\frac{|Q_1|^{\nu_j/2}}{2^{\nu_jp/2}\Gamma_p(\nu_j/2)}\,|U_j|^{(\nu_j-p-1)/2}\etr(-Q_1U_j/2),\qquad j\in\{2,\dots,k\}.
\]
The joint density of $U_2,\dots,U_k$ is obtained by multiplying the product of these densities by that of $Q_1$, and by integrating with respect to $Q_1$. Since $\nu=\sum_j\nu_j$, it equals
\[
\frac{\prod_{j\ge2}|U_j|^{(\nu_j-p-1)/2}}{2^{\nu p/2}\prod_{j\ge1}\Gamma_p(\nu_j/2)}\int_{\Spd}|Y|^{(\nu-p-1)/2}\etr\Bigl\{-Y\Bigl(I_p+\sum_{j\ge2}U_j\Bigr)\Big/2\Bigr\}\dd Y .
\]
The integrand is, up to the normalizing constant, the density of the $\W_p(\nu,K^{-1})$ distribution with $K=I_p+\sum_{j\ge2}U_j$, so the integral equals $2^{\nu p/2}\Gamma_p(\nu/2)|K|^{-\nu/2}$. To obtain the density with respect to the product Haar measure it suffices to multiply by $\prod_{j\ge2}|U_j|^{(p+1)/2}$, and this yields $f^*$. Regarding the last statement, $-2\log f^*(U_2,\dots,U_k)$ equals $\nu\log|I_p+\sum_{j\ge2}U_j|-\sum_{j\ge2}\nu_j\log|U_j|$ plus a constant, which is $M(I_p,U_2,\dots,U_k)$ plus a constant because $\log|I_p|=0$, and $M(I_p,U_2,\dots,U_k)=M(Q_1,\dots,Q_k)$ by the invariance of $M$ with $C=Q_1^{1/2}$.
\end{proof}

\begin{proof}[Proof of Theorem~\ref{thm:tworegion}]
For a region of the form~\eqref{eq:tworegions}, let us write $R_S=\{Y\in\Spd:\eig(Y)\in S\}$ and $U=A_1^{-1/2}\Delta A_2\Delta A_1^{-1/2}$. This matrix has the same eigenvalues as $A_1^{-1}\Delta A_2\Delta$, so $\Delta$ belongs to the region if and only if $U\in R_S$. The measure~\eqref{eq:measures} equals $|Y|^{\kappa/2}\,\dd\Haar(Y)$. By Lemma~\ref{lem:haar}(i), the change of variable $U=A_1^{-1/2}YA_1^{-1/2}$ preserves $\Haar$, and $|Y|=|A_1|\,|U|$, so the measure of $\{\Delta A_2\Delta:\Delta\in\mathcal D(A_1,A_2)\}$ is
\[
|A_1|^{\kappa/2}\int_{R_S}|U|^{\kappa/2}\,\dd\Haar(U),
\]
where the integral does not depend on $A_1$ and $A_2$.

On the other hand, for the true value of $\Delta$ the matrices $A_1$ and $\Delta A_2\Delta$ are independent, with distributions $\W_p(\nu_1,\Sigma_1)$ and $\W_p(\nu_2,\Sigma_1)$, so we can write $A_1=\Sigma_1^{1/2}Q_1\Sigma_1^{1/2}$ and $\Delta A_2\Delta=\Sigma_1^{1/2}Q_2\Sigma_1^{1/2}$, with $Q_1$ and $Q_2$ as in the statement. Then $A_1^{-1}\Delta A_2\Delta=\Sigma_1^{-1/2}Q_1^{-1}Q_2\Sigma_1^{1/2}$, which has the same eigenvalues as $Q_1^{-1}Q_2$ and as $Q_1^{-1/2}Q_2Q_1^{-1/2}$. Hence, the coverage probability is $\Prob(Q_1^{-1/2}Q_2Q_1^{-1/2}\in R_S)=\int_{R_S}f^*(U)\,\dd\Haar(U)$, with $f^*$ the density in Lemma~\ref{lem:density} for $k=2$.

The density of $Q_1^{-1/2}Q_2Q_1^{-1/2}$ with respect to the measure $|U|^{\kappa/2}\,\dd\Haar(U)$ is $|U|^{-\kappa/2}f^*(U)$, and $-2$ times its logarithm equals $\nu\log|I_p+U|-(\nu_2-\kappa)\log|U|=M_\kappa(I_p,U)$ plus a constant. Then, Lemma~\ref{lem:hdr} shows that, among the sets $R_S$ with probability content of at least $1-\alpha$, the integral is minimum for the HDR $\{U:M_\kappa(I_p,U)\le q\}$, for some constant $q$, which is one of the sets $R_S$ because it is defined in terms of the eigenvalues of $U$. The function $M_\kappa$ is affine invariant, because $\nu-(\nu_1+\kappa)-(\nu_2-\kappa)=0$. On the one hand, this implies that $M_\kappa(I_p,Q_1^{-1/2}Q_2Q_1^{-1/2})=M_\kappa(Q_1,Q_2)$, so $q$ is the quantile $q_{\alpha,\kappa}$ in the statement. On the other hand, it also implies that $M_\kappa(I_p,U)=M_\kappa(A_1,\Delta A_2\Delta)$ for $U=A_1^{-1/2}\Delta A_2\Delta A_1^{-1/2}$, so the corresponding region is $\mathcal D^{(\kappa)}_{1-\alpha}(A_1,A_2)$.
\end{proof}

\begin{proof}[Proof of Proposition~\ref{prop:tworeference}]
By taking $\Delta=I_p$ in the definition of $\mathcal D^{(\kappa)}_{1-\alpha}(A_1,A_2)$, the test rejects $H_0$ when $M_\kappa(A_1,A_2)>q_{\alpha,\kappa}$. The statistic~\eqref{eq:lrt2} equals $M_0(A_1,A_2)$ plus the constant $p(\nu_1\log\nu_1+\nu_2\log\nu_2-\nu\log\nu)$, so for $\kappa=0$ the test is the modified LRT with exact critical value. The characterization of unbiasedness is the case $k=2$ of Proposition~\ref{prop:kreference}, which is proved below, since
\[
M(A_1,\Delta A_2\Delta)+\kappa\log\frac{|\Delta A_2\Delta|}{|A_1|}=M_\kappa(A_1,\Delta A_2\Delta).\qedhere
\]
\end{proof}

\begin{proof}[Proof of Proposition~\ref{prop:twoumpu}]
The unscaled sample variances of the univariate samples $a^\top X_{1i}$ and $a^\top X_{2i}$ are $a^\top A_1a$ and $a^\top A_2a$. The UMPU test for the equality of the variances $a^\top\Sigma_1a$ and $a^\top\Sigma_2a$ accepts it if $B_a$ belongs to an interval, whose endpoints are determined by the conditions $\E_0(\phi)=\alpha$ and $\E_0(\phi B_a)=\alpha\E_0(B_a)$, where $\E_0$ denotes the expectation when the two variances are equal \citep[Section~5.3]{lehmann2022}. These endpoints are $b_1$ and $b_2$. Indeed, the first condition is that $[b_1,b_2]$ has probability $1-\alpha$ for the $\mathrm{Beta}(\nu_1/2,\nu_2/2)$ distribution. Regarding the second one, since $\E_0(\nu_1-\nu B_a)=0$, with $\nu=\nu_1+\nu_2$, once the first condition is satisfied it is equivalent to
\[
\int_{b_1}^{b_2}(\nu_1-\nu b)\,b^{\nu_1/2-1}(1-b)^{\nu_2/2-1}\,\dd b=0,
\]
and this is true because the integrand is twice the derivative of $b^{\nu_1/2}(1-b)^{\nu_2/2}$, which takes the same value at $b_1$ and $b_2$. Hence, this test is $\phi_a$. In consequence, the power of $\phi_a$ equals $\alpha$ if $a^\top\Sigma_1a=a^\top\Sigma_2a$, and it is not smaller than $\alpha$ otherwise, so $\phi_a$ is an unbiased test of $H_0:\Sigma_1=\Sigma_2$.

For $\Sigma_1$ as in~\eqref{eq:rankone}, the Sherman--Morrison formula yields $\Sigma_1^{-1}=\Sigma_2^{-1}-\xi aa^\top$, with $\xi=c/(1+c\,a^\top\Sigma_2a)$, and the null hypothesis corresponds to $\xi=0$. Let $\mu_1,\mu_2$ be the population means, $\theta_j=\Sigma_j^{-1}\mu_j$ and $S_j=A_j+n_j\bar X_j\bar X_j^\top$ for $j\in\{1,2\}$. As in the proof of Proposition~\ref{prop:umpu}, up to a factor that does not depend on the data the density of the two samples is
\[
\exp\bigl[\xi U-\tr\{\Sigma_2^{-1}(S_1+S_2)\}/2+n_1\theta_1^\top\bar X_1+n_2\theta_2^\top\bar X_2\bigr],\qquad U=a^\top S_1a/2 .
\]
This is an exponential family whose natural parameters are $\xi$ and, up to constants, $\Sigma_2^{-1}$, $\theta_1$ and $\theta_2$. They take any value such that $\Sigma_2^{-1}$ and $\Sigma_2^{-1}-\xi aa^\top$ are positive definite, which is a convex open set. Within this family, $H_0$ is the hypothesis $\xi=0$, and the statistic that corresponds to the nuisance parameters is $T=(S_1+S_2,\bar X_1,\bar X_2)$ or, equivalently, $T=(A_1+A_2,\bar X_1,\bar X_2)$. For a fixed value of $T$, the variable
\[
B_a=\frac{2U-n_1(a^\top\bar X_1)^2}{a^\top(A_1+A_2)a}
\]
is an increasing linear function of $U$. Moreover, it is independent of $T$ under $H_0$, because its distribution does not depend on the nuisance parameters \citep[Corollary~5.1.1]{lehmann2022}. Then, Theorem~5.1.1 of \citet{lehmann2022} shows that the UMPU test of $\xi=0$ against $\xi\neq0$ rejects when $B_a$ does not belong to an interval, whose endpoints are determined by the same two conditions as above, so it is $\phi_a$.

The rest of the proof is the same as that of Proposition~\ref{prop:umpu}. Any unbiased test of $H_0:\Sigma_1=\Sigma_2$ is also unbiased if only the alternatives~\eqref{eq:rankone} are considered, so its power against any of them is not greater than that of $\phi_a$, and if both powers are equal for all these alternatives then the two tests are equal almost surely, because the distributions of the sufficient statistic $(U,T)$ form a complete family. Hence, a UMPU test of $H_0$ would coincide with $\phi_a$ for every $a$. However, for $p\ge2$ the tests $\phi_a$ and $\phi_b$ for two linearly independent vectors $a$ and $b$ are different: for $j\in\{1,2\}$ the pair $(a^\top A_ja,b^\top A_jb)$ can take any value in $(0,\infty)^2$, so the pair $(B_a,B_b)$ can take any value in $(0,1)^2$, and the probability that $\phi_a$ rejects $H_0$ and $\phi_b$ does not is positive.
\end{proof}

\begin{proof}[Proof of Theorem~\ref{thm:integrated2}]
Since $A_1$ and $A_2$ are independent, for a fixed value of $A_1$ we can apply the identity in Theorem~\ref{thm:integrated} to the function $\phi(A_1,\cdot)$ and the matrix $A_2\sim\W_p(\nu_2,\Sigma_2)$. By taking expectations with respect to $A_1$, whose distribution does not depend on $\Sigma_2$, Tonelli's theorem yields the first identity.

If the test is affine invariant then, by taking $C=A_1^{-1/2}$, we have $\phi(A_1,Y)=\phi(I_p,A_1^{-1/2}YA_1^{-1/2})$. By Lemma~\ref{lem:haar}(i), the map $Y\mapsto A_1^{-1/2}YA_1^{-1/2}$ preserves $\Haar$, so the integral of $1-\phi(A_1,Y)$ with respect to $Y$ equals $\int_{\Spd}\{1-\phi(I_p,Y)\}\,\dd\Haar(Y)$ for every $A_1$, and the second identity follows.

Moreover, under $H_0$ we can write $A_j=\Sigma^{1/2}Q_j\Sigma^{1/2}$, where $\Sigma$ is the common covariance matrix and $Q_1,Q_2$ are independent with $Q_j\sim\W_p(\nu_j,I_p)$. Hence, for an affine-invariant test $\phi(A_1,A_2)=\phi(Q_1,Q_2)=\phi(I_p,Q_1^{-1/2}Q_2Q_1^{-1/2})$, and the expectation of this variable is $\int\phi(I_p,U)f^*(U)\,\dd\Haar(U)$ for every $\Sigma$, with $f^*$ the density in Lemma~\ref{lem:density} for $k=2$. If the test has level $\alpha$ then $\int\{1-\phi(I_p,U)\}f^*(U)\,\dd\Haar(U)\ge1-\alpha$, and Lemma~\ref{lem:hdr} with $\psi(U)=1-\phi(I_p,U)$ shows that the integral of $\psi$ is minimum when the acceptance region is the HDR of $f^*$. By Lemma~\ref{lem:density} this HDR is $\{U:M_0(I_p,U)\le q_{\alpha,0}\}$, and it corresponds to the modified LRT with exact critical value, since $M_0(I_p,U)=M_0(A_1,A_2)$ for $U=A_1^{-1/2}A_2A_1^{-1/2}$. Finally, the measure of the HDR is the Haar volume of $\{\Delta A_2\Delta:\Delta\in\mathcal D_{1-\alpha}(A_1,A_2)\}$, as shown in the proof of Theorem~\ref{thm:tworegion} for $\kappa=0$.
\end{proof}

\begin{proof}[Proof of Theorem~\ref{thm:ksample}]
(i) For a region of the form~\eqref{eq:kregions}, let $R^*=\{(U_2,\dots,U_k):(I_p,U_2,\dots,U_k)\in R\}$ and $U_j=A_1^{-1/2}\Delta_jA_j\Delta_jA_1^{-1/2}$. By the invariance of $R$ with $C=A_1^{-1/2}$, $(\Delta_2,\dots,\Delta_k)$ belongs to the region if and only if $(U_2,\dots,U_k)\in R^*$. By Lemma~\ref{lem:haar}(i), each of the maps $Y_j\mapsto A_1^{-1/2}Y_jA_1^{-1/2}$ preserves $\Haar$, so the size of the region is the product Haar measure of $R^*$, for every $A_1,\dots,A_k$. On the other hand, for the true values of $\Delta_2,\dots,\Delta_k$ the matrices $A_1,\Delta_2A_2\Delta_2,\dots,\Delta_kA_k\Delta_k$ can be written as $\Sigma_1^{1/2}Q_j\Sigma_1^{1/2}$, $j\in\{1,\dots,k\}$, with $Q_1,\dots,Q_k$ as in the statement. By using again the invariance of $R$, first with $C=\Sigma_1^{-1/2}$ and then with $C=Q_1^{-1/2}$, the region contains the true values if and only if the matrices $Q_1^{-1/2}Q_jQ_1^{-1/2}$, $j\in\{2,\dots,k\}$, belong to $R^*$, so the coverage probability is the integral of $f^*$ over $R^*$.

By Lemma~\ref{lem:hdr}, the minimum of the product Haar measure of $R^*$ among the sets with probability content of at least $1-\alpha$ is attained at the HDR of $f^*$. By Lemma~\ref{lem:density}, this is the set where $M(I_p,U_2,\dots,U_k)\le q_\alpha$. It corresponds to $R=\{(Y_1,\dots,Y_k):M(Y_1,\dots,Y_k)\le q_\alpha\}$, which is an affine-invariant set because $M$ is affine invariant, so the optimal region is $\mathcal D_{1-\alpha}(A_1,\dots,A_k)$. Finally, $(I_p,\dots,I_p)$ does not belong to this region if and only if $M(A_1,\dots,A_k)>q_\alpha$, and the statistic~\eqref{eq:lrtk} equals $M(A_1,\dots,A_k)$ plus a constant, so this is the modified LRT with exact critical value.

(ii) For fixed values of $A_1,\dots,A_{k-1}$, we can apply the identity in Theorem~\ref{thm:integrated} to the function $\phi(A_1,\dots,A_{k-1},\cdot)$ and the matrix $A_k$, to integrate with respect to $\Sigma_k$. By repeating this argument for $\Sigma_{k-1},\dots,\Sigma_2$, and by Tonelli's theorem, the left-hand side equals
\[
\E_{\Sigma_1}\Bigl[\int_{\Spd}\!\!\cdots\int_{\Spd}\{1-\phi(A_1,Y_2,\dots,Y_k)\}\,\dd\Haar(Y_2)\cdots\dd\Haar(Y_k)\Bigr].
\]
By the invariance of $\phi$ with $C=A_1^{-1/2}$, and by Lemma~\ref{lem:haar}(i) applied to each of the maps $Y_j\mapsto A_1^{-1/2}Y_jA_1^{-1/2}$, the integral inside the expectation is the same if $A_1$ is replaced with $I_p$. This proves the identity.

The optimality of the modified LRT is obtained as in the proof of Theorem~\ref{thm:integrated2}. Under $H_0$ the expectation of $\phi(A_1,\dots,A_k)$ equals the integral of $\phi(I_p,U_2,\dots,U_k)f^*(U_2,\dots,U_k)$ with respect to the product Haar measure, for every value of the common covariance matrix. Hence, by Lemma~\ref{lem:hdr} with $\psi=1-\phi(I_p,\cdot)$, the integrated probability of a type II error is minimum when the acceptance region is the HDR of $f^*$, which is the one found in (i).

It only remains to prove the statement after the theorem; that is, that the integrated type II error of an affine-invariant test is the same if any other of the covariance matrices is fixed instead of $\Sigma_1$. For instance, if $\Sigma_2$ is fixed then the same reasoning shows that it equals the integral of $1-\phi(Y_1,I_p,Y_3,\dots,Y_k)$ with respect to $Y_1,Y_3,\dots,Y_k$. By the invariance of $\phi$ with $C=Y_1^{-1/2}$,
\[
\phi(Y_1,I_p,Y_3,\dots,Y_k)=\phi\bigl(I_p,Y_1^{-1},Y_1^{-1/2}Y_3Y_1^{-1/2},\dots,Y_1^{-1/2}Y_kY_1^{-1/2}\bigr).
\]
For each value of $Y_1$, by Lemma~\ref{lem:haar}(i) the integral with respect to $Y_3,\dots,Y_k$ does not change if $Y_1^{-1/2}Y_jY_1^{-1/2}$ is replaced with $Y_j$. Then, by Lemma~\ref{lem:haar}(ii) we can make the change of variable $Y_2=Y_1^{-1}$, and we obtain the integral of $1-\phi(I_p,Y_2,\dots,Y_k)$ with respect to $Y_2,\dots,Y_k$. The proof for the rest of the covariance matrices is the same.
\end{proof}

\begin{proof}[Proof of Proposition~\ref{prop:kreference}]
Let $U_j=A_1^{-1/2}\Delta_jA_j\Delta_jA_1^{-1/2}$. As in the proof of Theorem~\ref{thm:tworegion}, the measure~\eqref{eq:measures} equals $|Y|^{\kappa/2}\,\dd\Haar(Y)$ and $|\Delta_jA_j\Delta_j|=|A_1|\,|U_j|$, so the size of the region is the measure of the corresponding set of matrices $(U_2,\dots,U_k)$ with respect to $\prod_{j\ge2}|U_j|^{\kappa/2}\,\dd\Haar(U_j)$, multiplied by $|A_1|^{(k-1)\kappa/2}$. Hence, by Lemma~\ref{lem:hdr} the optimal region is given by the HDR of the density $f^*$ in Lemma~\ref{lem:density} with respect to this measure; that is, by the set where the function
\[
g_\kappa(U_2,\dots,U_k)=f^*(U_2,\dots,U_k)\prod_{j=2}^k|U_j|^{-\kappa/2}
\]
is not smaller than some constant. By Lemma~\ref{lem:density}, up to an additive constant the function $-2\log g_\kappa$ equals $M(I_p,U_2,\dots,U_k)+\kappa\sum_{j\ge2}\log|U_j|$. Since $|U_j|=|\Delta_jA_j\Delta_j|/|A_1|$ and $M$ is affine invariant, this is the region in the statement. For $\kappa=0$ the resulting test is the modified LRT, which is unbiased \citep{perlman1980}. For any $\kappa$ the test is affine invariant, so its null distribution does not depend on the common covariance matrix.

Let $\kappa\neq0$. We denote by $\Lambda_\kappa$ the measure $\prod_{j\ge2}|U_j|^{\kappa/2}\,\dd\Haar(U_j)$, so that $g_\kappa$ is the density of the matrices $U_j=A_1^{-1/2}A_jA_1^{-1/2}$ with respect to $\Lambda_\kappa$ under $H_0$. The test accepts $H_0$ if $(U_2,\dots,U_k)$ belongs to $\omega=\{g_\kappa\ge t\}$, for some $t>0$. This set has probability $1-\alpha>0$ under $H_0$, so $\Lambda_\kappa(\omega)>0$, and $\Lambda_\kappa(\omega)\le1/t<\infty$ because $1\ge\int_\omega g_\kappa\,\dd\Lambda_\kappa\ge t\,\Lambda_\kappa(\omega)$. Moreover, since $g_\kappa-t$ is nonnegative in $\omega$ and negative in its complement, for any other set $\omega'$ with $\Lambda_\kappa(\omega')<\infty$ we have
\begin{equation}\label{eq:maxset}
\int_{\omega'}(g_\kappa-t)\,\dd\Lambda_\kappa\le\int_{\omega}(g_\kappa-t)\,\dd\Lambda_\kappa .
\end{equation}

Consider the alternatives with $\Sigma_2=cI_p$ and $\Sigma_j=I_p$ for $j\neq2$, and let $\beta(c)$ be the probability of accepting $H_0$, so that $\beta(1)=1-\alpha$. The matrices $A_2/c$ and $A_j$, $j\neq2$, have the distributions of the matrices $Q_j$ in Lemma~\ref{lem:density}, so the distribution of $(U_2/c,U_3,\dots,U_k)$ is that of $(U_2,\dots,U_k)$ under $H_0$. Therefore, $\beta(c)$ is the probability under $H_0$ of the set
\[
\omega_c=\{(U_2,\dots,U_k):(cU_2,U_3,\dots,U_k)\in\omega\};
\]
that is, $\beta(c)=\int_{\omega_c}g_\kappa\,\dd\Lambda_\kappa$. By Lemma~\ref{lem:haar}(i), the change of variable $U_2\mapsto cU_2$ preserves $\Haar$, and it multiplies $|U_2|$ by $c^p$, so $\Lambda_\kappa(\omega_c)=c^{-\kappa p/2}\Lambda_\kappa(\omega)$. Hence, by taking $\omega'=\omega_c$ in~\eqref{eq:maxset}, the function
\[
c\mapsto\beta(c)-t\,c^{-\kappa p/2}\Lambda_\kappa(\omega),\qquad c>0,
\]
attains its maximum at $c=1$. This function is differentiable, because the distributions of $(A_1,\dots,A_k)$ under these alternatives form an exponential family with natural parameter $-1/(2c)$ \citep[Theorem~2.7.1]{lehmann2022}, so its derivative at $c=1$ is zero. This means that $\beta'(1)=-(\kappa p/2)\,t\,\Lambda_\kappa(\omega)\neq0$. In consequence, $\beta(c)>1-\alpha$ for some values of $c$, on one side of $c=1$, and the power of the test against the corresponding alternatives is smaller than $\alpha$. This shows that the test is biased for $\kappa\neq0$.
\end{proof}

\subsection{Proofs of the results in Section~\ref{sec:largep} of the paper}

\begin{proof}[Proof of Theorem~\ref{thm:dual}]
Under $H_0$ we have $B\sim\W_\nu(p,I_\nu)$, and $\widetilde T_m=\tr(B)-m\log|B|$, so (i) is just Proposition~\ref{prop:exact} for a Wishart matrix of dimension $\nu$ with $p\ge\nu$ degrees of freedom. The density of this distribution with respect to the Lebesgue measure is proportional to $|B|^{(p-\nu-1)/2}\etr(-B/2)$, so its density with respect to $|B|^{-s}\,\dd B$ is proportional to $|B|^{(p-\nu-1)/2+s}\etr(-B/2)$. For $s=(m+\nu+1-p)/2$ the exponent of $|B|$ is $m/2$, and $-2$ times the logarithm of the density equals $\widetilde T_m$ plus a constant, so the acceptance region of $\widetilde\phi_m$ is a highest density region. For $m=p$ we have $s=(\nu+1)/2$, which corresponds to the Haar measure. This proves (ii).

To show (iii), let us write $Z=\Psi^{1/2}Z_0$, where the entries of $Z_0$ are independent standard normal variables, and let $B_0=Z_0^\top Z_0\sim\W_\nu(p,I_\nu)$ and $G=Z_0B_0^{-1/2}$, so that $Z_0=GB_0^{1/2}$ and $G^\top G=I_\nu$. First, we show that $G$ and $B_0$ are independent. Let $O$ be a random $p\times p$ orthogonal matrix, independent of $Z_0$ and with the uniform distribution; that is, the one that is invariant under multiplication by orthogonal matrices. Since $OZ_0$ has the same distribution as $Z_0$ and $(OZ_0)^\top OZ_0=B_0$, the pair $(OG,B_0)$ has the same distribution as $(G,B_0)$. On the other hand, given $Z_0$ the distribution of $OG$ does not depend on the value of $G$, because any two $p\times\nu$ matrices with orthonormal columns can be transformed into one another by left multiplication by an orthogonal matrix, so $OG$ is independent of $Z_0$ and, in particular, of $B_0$. Therefore, $G$ is also independent of $B_0$.

Let $K=G^\top\Psi G$, which is a $\nu\times\nu$ positive definite matrix. If $N=B_0^{1/2}K^{1/2}$ then $B=Z^\top Z=B_0^{1/2}KB_0^{1/2}=NN^\top$, which has the same eigenvalues as $N^\top N=K^{1/2}B_0K^{1/2}$. Given $G$, the distribution of the latter matrix is $\W_\nu(p,K)$ \citep[Theorem~3.2.5]{muirhead1982}. Since $\widetilde T_m$ depends on $B$ only through its eigenvalues, given $G$ the probability that $\widetilde\phi_m$ rejects $H_0$ is the power of the test $\phi_m$ in Theorem~\ref{thm:unbiased} with the roles of $p$ and $\nu$ exchanged, when the null hypothesis is that the covariance matrix is $I_\nu$ and its true value is $K$. If $m=p$ this test is unbiased, so this conditional probability is not smaller than $\alpha$, whatever the value of $K$. By taking expectations with respect to $G$, it follows that the power of $\widetilde\phi_p$ is not smaller than $\alpha$ for any $\Psi$.

If $m\neq p$, consider the scale alternatives $\Sigma=c\Sigma_0$, for which $\Psi=cI_p$ and $K=cI_\nu$. Along these alternatives, the power of $\widetilde\phi_m$ is that of $\phi_m$ in Theorem~\ref{thm:unbiased} with the roles of $p$ and $\nu$ exchanged. It follows that it is minimum for $c=m/p$, and that it is greater for any other value of $c$. Hence, the power at $c=m/p$ is smaller than its value at $c=1$, which is $\alpha$, so the test is biased.
\end{proof}

\section{Additional numerical results}\label{sec:addnum}

The four calibrations of the modified LRT are described in Section~\ref{sec:sim} of the paper. The Bartlett correction multiplies the test statistic by $1-(2p^2+3p-1)/\{6\nu(p+1)\}$ for one sample \citep[Section~10.8]{anderson2003} and by $1-(2p^2+3p-1)\{\sum_j\nu_j^{-1}-\nu^{-1}\}/\{6(p+1)(k-1)\}$ for $k$ samples \citep{box1949}. To make sure that the RMT and CLT formulas were correctly implemented, we checked by simulation, with $p$ between $30$ and $100$, that the standardized statistics have means within $0.01$ of $0$ and standard deviations between $1.006$ and $1.029$. By invariance, the distributions of the test statistics depend only on the eigenvalues of $\Sigma_0^{-1}\Sigma$ or $\Sigma_2^{-1}\Sigma_1$, respectively. Thus, for the one-sample problem we made use of the representation in Proposition~\ref{prop:exact} of the paper, and for the $k$-sample problem we generated Wishart matrices directly.

\subsection{One sample}

The empirical sizes of the one-sample tests at levels $0.05$ and $0.01$ are shown in Table~\ref{tab:size1}. The size of the exact test is between $0.046$ and $0.053$ at level $0.05$, and between $0.009$ and $0.011$ at level $0.01$.

\begin{table}[!htbp]
\centering\small
\caption{Empirical size of the one-sample tests of $H_0:\Sigma=\Sigma_0$ ($20{,}000$ replicates). RMT is the correction of \citet{bai2009}.}
\label{tab:size1}
\input{tab_size_one.tex}
\end{table}

\begin{figure}[!htbp]
\centering
\includegraphics[width=\textwidth]{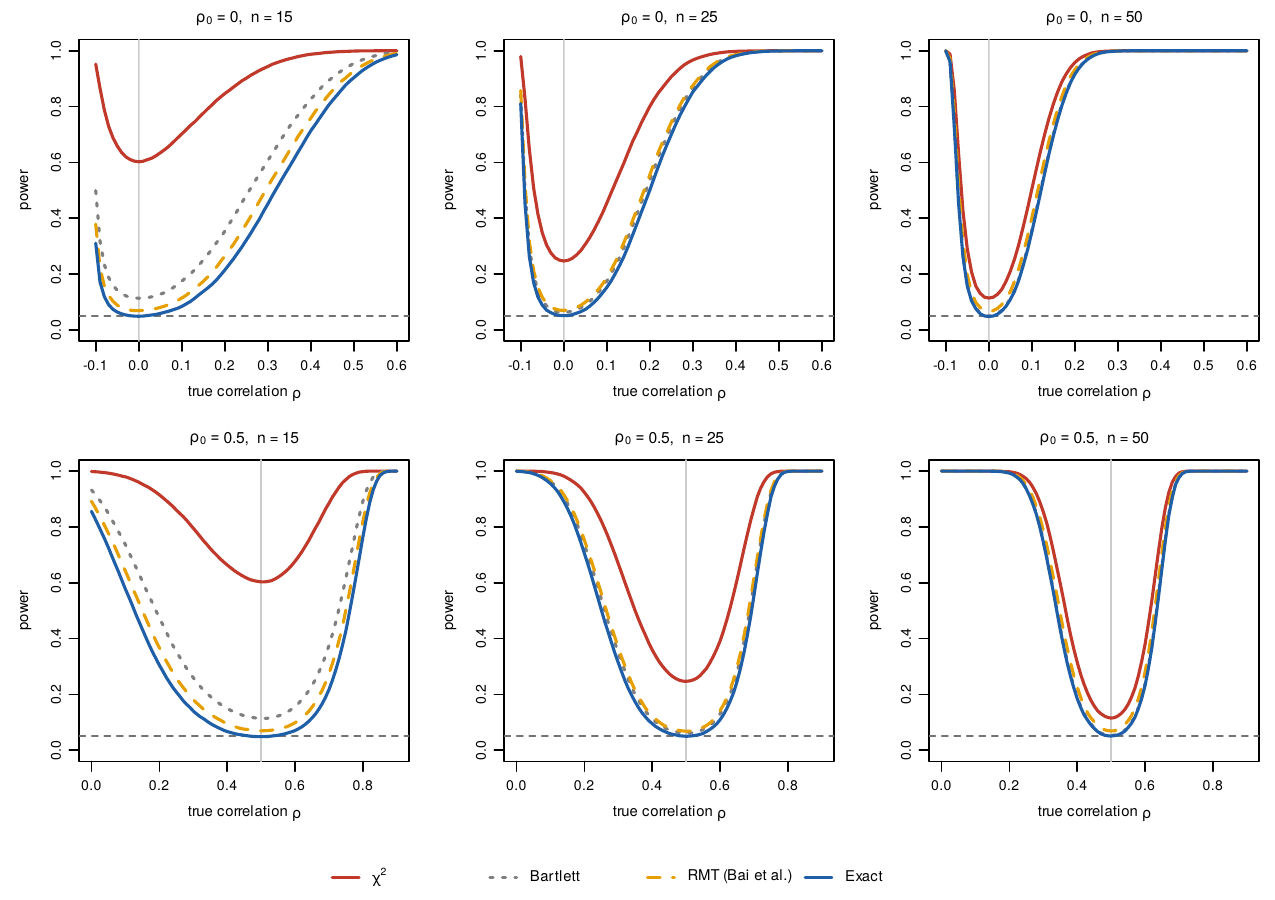}
\caption{Power under equicorrelation: $H_0:\Sigma=R(\rho_0)$ with data from $\N_{10}\{\mu,R(\rho)\}$, level $0.05$, $20{,}000$ replicates per point.}
\label{fig:equi}
\end{figure}

In Figure~\ref{fig:equi} the null hypothesis is $\Sigma_0=R(\rho_0)$ and the data are generated with covariance matrix $R(\rho)$, where $R(\rho)$ denotes the matrix with ones in the diagonal and all the off-diagonal entries equal to $\rho$. The most noticeable feature here is the lack of symmetry of the power function around $\rho_0$. For $\rho_0=0$ negative correlations are easier to detect, because the eigenvalue $1+(p-1)\rho$ quickly approaches zero. On the contrary, for $\rho_0=0.5$ it is easier to detect stronger correlations. For example, $\rho=0.75$ reduces the $p-1$ eigenvalues $(1-\rho)/(1-\rho_0)$ to one half, whereas for $\rho=0.25$ they are only multiplied by $1.5$. This is in concordance with the multiplicative nature of the Haar measure.

\subsection{Comparison with the exact test of Gupta and Bodnar}\label{sec:gb}

\citet{gupta2014} proposed a different exact test for the one-sample problem. Let us denote by $a_j$ the $j$th column of $A$, and by $a_{jj}$ and $\sigma_{0,jj}$ the $j$th diagonal elements of $A$ and $\Sigma_0$, respectively. It is not hard to check that their test statistic can be written as
\begin{equation}\label{eq:gb}
T_{\mathrm{GB}}=\max_{j\in\{1,\dots,p\}}\bigl(a_j^\top\Sigma_0^{-1}a_j/a_{jj}-a_{jj}/\sigma_{0,jj}\bigr),
\end{equation}
and the null hypothesis is rejected for large values of $T_{\mathrm{GB}}$. For $\Sigma_0=I_p$ the terms in~\eqref{eq:gb} are simply $\sum_{i\neq j}a_{ij}^2/a_{jj}$, so this test looks for changes in the columns of the covariance matrix. Under $H_0$ each of these terms has a $\chi^2_{p-1}$ distribution, and the critical value for their maximum can be obtained by simulation. This test is also valid when $p\ge n$.

Some care is needed with the critical value, however, because $T_{\mathrm{GB}}$ is not affine invariant. Although Theorem~3 in \citet{gupta2014} states that its null distribution does not depend on $\Sigma_0$, this is true for each of the terms in~\eqref{eq:gb}, but not for their joint distribution. For instance, for $n=30$ and level $0.05$, if the critical value for $\Sigma_0=I_p$ is used when $\Sigma_0$ has unit diagonal and all the off-diagonal entries equal to $0.9$, then the actual size of the test is $0.064$ for $p=2$ and $0.023$ for $p=10$. Hence, to have an exact test for $\Sigma_0\neq I_p$ the critical value must be simulated for each particular $\Sigma_0$ or, alternatively, the test can be applied to $\Sigma_0^{-1/2}A\Sigma_0^{-1/2}$ with the identity matrix as the target.

It is also worth noting that $T_{\mathrm{GB}}$ is proportional to the scale of $A$. This implies, on the one hand, that this test is biased, since its power is smaller than $\alpha$ for all the alternatives $\Sigma=c\Sigma_0$ with $c<1$. On the other hand, if a matrix $Y$ belongs to its acceptance region then so does $tY$ for all $t\in(0,1)$, so from Lemma~\ref{lem:haar}(iv) of the paper this region has infinite Haar measure. By Theorem~\ref{thm:integrated} of the paper, its integrated type II error is infinite, whereas that of the modified LRT is finite.

\begin{figure}[!htbp]
\centering
\includegraphics[width=\textwidth]{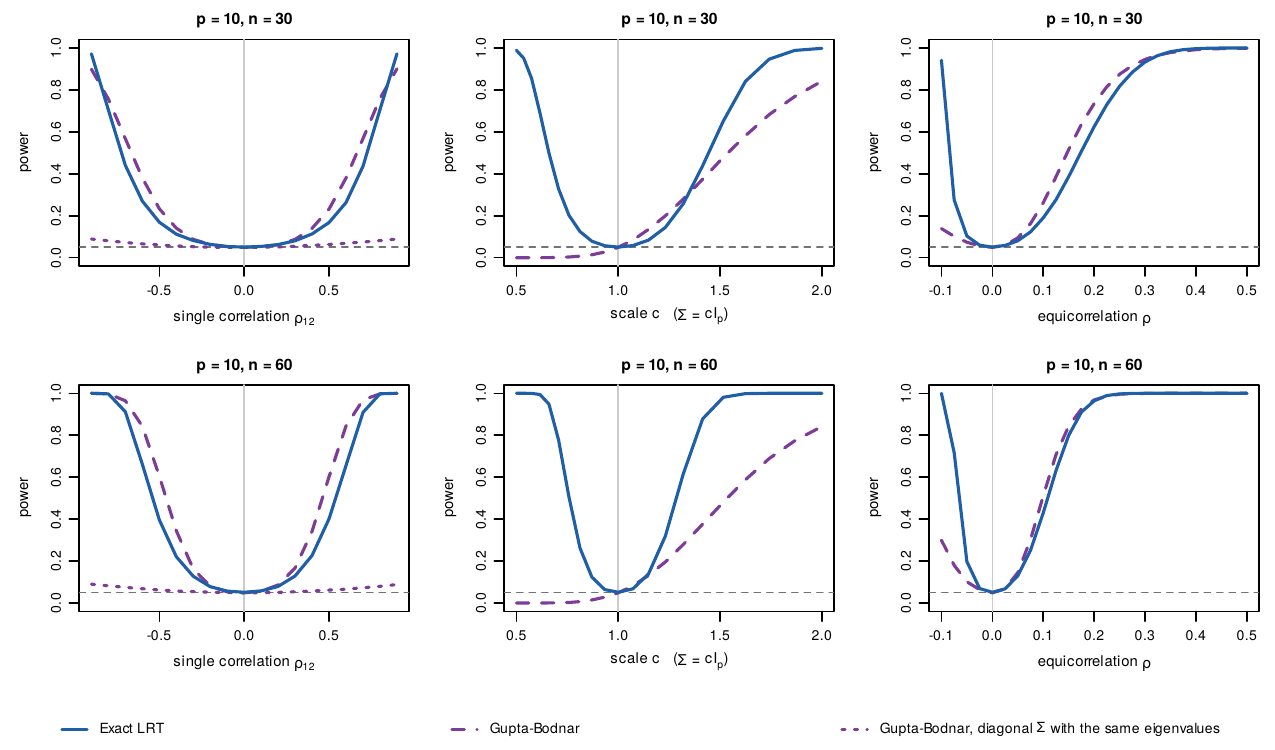}
\caption{Power of the exact LRT and of the test of \citet{gupta2014} for $H_0:\Sigma=I_{10}$ at level $0.05$. Left: a single nonzero correlation $\rho_{12}$ (and, for the dotted line, $\Sigma=\mathrm{diag}(1+\rho_{12},1-\rho_{12},1,\dots,1)$). Center: scale alternatives. Right: equicorrelated alternatives. $20{,}000$ replicates per point with common random numbers; critical values for the test of Gupta and Bodnar from $2\times10^5$ null draws.}
\label{fig:gb}
\end{figure}

Of course, this does not mean that the modified LRT has greater power for all the alternatives. In Figure~\ref{fig:gb} we compare the two tests for $\Sigma_0=I_p$, with $p=10$ and $n=30,60$. The first column shows the power when only one of the correlations is different from zero, which is the scenario considered in \citet{gupta2014}. In this case their test is superior, except for correlations close to $\pm1$ when $n=30$. For instance, for a correlation of $0.5$ its power is $0.23$ for $n=30$ and $0.60$ for $n=60$, whereas the exact LRT has a power of $0.17$ and $0.40$, respectively. It is also more powerful for equicorrelated alternatives with moderate $\rho>0$, although the difference is smaller, but not for $\rho<0$. The situation is reversed for changes in the variances. For scale alternatives with $c\approx1.5$ and $n=60$ the power is $0.98$ for the LRT and $0.48$ for the test of Gupta and Bodnar, and the latter has practically no power for $c<1$. Moreover, its power along these alternatives does not improve with the sample size. The dotted line in the first column corresponds to the diagonal matrices having the same eigenvalues as those with a single nonzero correlation. By invariance, the power of the LRT is the same in both cases, but the test of Gupta and Bodnar is hardly able to detect these alternatives.

In summary, the two exact tests are complementary. The test of Gupta and Bodnar is to be preferred if the deviations from the null hypothesis are expected to appear only in a few correlations, and the modified LRT if there is no information about the type of alternative or if the variances may also change.

\subsection{Several samples}

The results for the $k$-sample problem at levels $0.05$ and $0.01$, shown in Table~\ref{tab:sizek}, are quite similar to those for a single sample. The $\chi^2$ approximation fails even for moderate dimensions, with sizes of $0.87$ for $p=10$ and $n_1=n_2=15$, and $1.00$ for $p=20$ and $n_1=n_2=25$. Box's correction is accurate for moderate sample sizes, but its size increases to $0.11$--$0.13$ for $p=10$ with samples of size $15$, and to $0.33$ and $0.48$ for $p=20$ with two and three samples of size $25$, respectively. The CLT method, in turn, is liberal for small $p$, with sizes close to $0.10$ for $p=2$. The exact method keeps the nominal level for $k=2$ and $k=3$, both for balanced and unbalanced designs, with sizes between $0.047$ and $0.053$ at level $0.05$ and between $0.009$ and $0.011$ at level $0.01$. The computation of its critical values takes less than $0.3$ seconds in all these cases. In comparison, when they are estimated from $4\times10^4$ null draws, which takes between one and three seconds, the size of the resulting test for four of these designs is between $0.048$ and $0.052$ at level $0.05$, so the additional error is not large but it is avoidable.

\begin{table}[!htbp]
\centering\small
\caption{Empirical size of the $k$-sample tests of $H_0:\Sigma_1=\dots=\Sigma_k$ ($20{,}000$ replicates). CLT is \citet[Theorem~4]{jiang2013}.}
\label{tab:sizek}
\input{tab_size_k.tex}
\end{table}

\begin{figure}[!htbp]
\centering
\includegraphics[width=\textwidth]{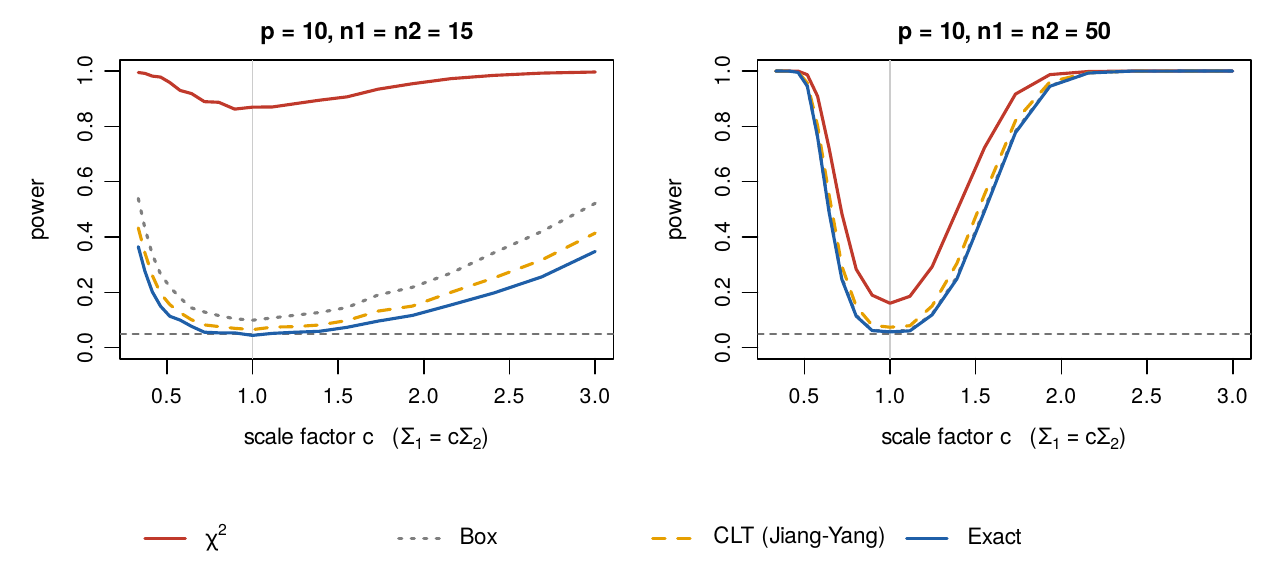}
\caption{Power of the two-sample tests at level $0.05$ for $p=10$, against the scale alternatives $\Sigma_1=c\Sigma_2$. $5{,}000$ replicates per point.}
\label{fig:powerk}
\end{figure}

The power curves for the comparison of two covariance matrices against the scale alternatives $\Sigma_1=c\Sigma_2$ are shown in Figure~\ref{fig:powerk}. As in the one-sample case, the higher curves of the approximate methods are only due to their inflated size.

\subsection{More variables than degrees of freedom}\label{sec:suplargep}

For the case $p\ge n$ we consider the test $\widetilde\phi_p$ of Section~\ref{sec:largep} of the paper, with exact critical value, and also with the $\chi^2$, Bartlett and RMT calibrations that are obtained by exchanging the roles of $p$ and $\nu$. They are compared with the test of \citet{ledoit2002}, based on the statistic
\[
W=\frac1p\tr\{(S-I_p)^2\}-\frac p\nu\Bigl(\frac1p\tr S\Bigr)^2+\frac p\nu,\qquad S=A/\nu,
\]
for $\Sigma_0=I_p$, where $\nu pW/2$ is approximated by a $\chi^2_{p(p+1)/2}$ distribution.

\begin{table}[!htbp]
\centering\small
\caption{Empirical size of the one-sample tests for $p\ge n$ ($20{,}000$ replicates). The $\chi^2$, Bartlett (Bart.) and RMT calibrations are applied to the statistic $\widetilde T_p$ with the roles of $p$ and $\nu$ exchanged, and LW is the test of \citet{ledoit2002}.}
\label{tab:sizelargep}
\input{tab_size_large_p.tex}
\end{table}

The empirical sizes are shown in Table~\ref{tab:sizelargep}. The behavior of the calibrations of $\widetilde\phi_p$ is similar to the case $n\ge p+1$: the $\chi^2$ approximation fails in all the scenarios, the Bartlett correction is useful only if $p$ is much larger than $n$, and the RMT correction is slightly liberal for small $n$. The Bartlett correction obtained in this way is the main term of the approximation of \citet{srivastava2006}, which also includes a second order term. Since the exact distribution is available, the size of the resulting test can be computed without simulation. At level $0.05$ it is $0.052$ for $(p,n)=(50,20)$, which is a clear improvement, but it is still $0.076$ for $(100,50)$, $0.30$ for $(50,40)$ and $0.44$ for $(20,20)$.\footnote{The constant $2\nu^2+3\nu+1$ in the correction factor of \citet[Section~3]{srivastava2006} seems to be a misprint for $2\nu^2+3\nu-1$, which is the one used here. The effect on the previous sizes is smaller than $0.005$.} We also computed the exact size of his approximation for the $26$ cases in his Table~4, and all of them agree with the values that he obtained by simulation, with differences smaller than $2.4$ standard errors. The test of Ledoit and Wolf (LW) is quite reliable, although at level $0.01$ its size is up to $0.019$ for small sample sizes. The size of the exact test is between $0.047$ and $0.053$ at level $0.05$, and between $0.009$ and $0.011$ at level $0.01$.

The power of the three tests is compared in Section~\ref{sec:simlargep} of the paper, where the critical values of the tests of Ledoit and Wolf and of Gupta and Bodnar were obtained by simulation from $5\times10^4$ null draws. It is shown there that the power of the LW test falls below the nominal level for the scale alternatives with $c<1$. The same happens for the statistic $T_2$ that \citet{srivastava2006} used in his comparisons, which, up to a linear transformation, only differs from $W$ in a factor $\nu^2/\{(\nu-1)(\nu+2)\}$ for its quadratic part, and whose power can be smaller than $0.03$ for $p=50$ and $n=20$. We also considered the case of a single nonzero correlation, but for these dimensions the three tests have very low power, not greater than $0.22$ even for a correlation of $0.95$.

\subsection{Non-normal data}\label{sec:robust}

Table~\ref{tab:robust} shows the sizes of the one-sample tests for data generated from the normal distribution, from a multivariate $t_5$ distribution and from a skewed distribution with independent standardized $\chi^2_4$ coordinates. In the three cases the data were transformed to have covariance matrix $\Sigma_0$, an autoregressive matrix with parameter $0.5$. None of the methods is useful for non-normal data. For $p\in\{5,10\}$ and $n\in\{25,50,100\}$, the size of the exact test at level $0.05$ is between $0.44$ and $0.92$ for the $t_5$ distribution, and between $0.25$ and $0.35$ for the skewed distribution, and the problem does not disappear as $n$ increases. The columns for normal data agree with Table~\ref{tab:size1} up to Monte Carlo error, which serves as a check for the representation of the test statistic used there.

\begin{table}[!htbp]
\centering\small
\caption{Empirical size at level $0.05$ of the one-sample tests under non-normal data ($5{,}000$ replicates of directly simulated samples). The $\chi^2$ columns for skewed data are omitted.}
\label{tab:robust}
\input{tab_robustness.tex}
\end{table}

\section{Application: mountain brushtail possums}\label{sec:possums}

\citet{lindenmayer1995} studied the morphological variation among the populations of the mountain brushtail possum at seven sites of eastern Australia. They used canonical variate analysis, which relies on the assumption of a common covariance matrix. The version of their data in the \textsf{R} package \texttt{DAAG} \citep{daag2025} contains $p=9$ measurements of $104$ animals: the lengths of the head, body, tail, foot, ear and eye, the width of the skull, and the girths of the chest and belly. One of the animals was discarded because of a missing value.

There are only seven animals at two of the sites. Since $\nu_j=6<p$, their unscaled sample covariance matrices are singular and they cannot be included in the test. The sample sizes of the other five sites are $33$, $12$, $13$, $13$ and $18$, so most of the $\nu_j$ are not much larger than $p$. In fact, the exact distribution can be used to compute the true size of the asymptotic methods for these sample sizes: at nominal level $0.05$ it is $0.97$ for the $\chi^2$ approximation, $0.19$ for Box's correction and $0.065$ for the CLT method.

The test of \citet{henze1990} does not reject the normality of the data for four of the sites, with $p$-values not smaller than $0.38$. The $p$-value for the remaining one, Cambarville, is $0.03$, but this is due to an animal whose skull width is more than six standard deviations away from the mean of the rest; without it, the $p$-value is $0.17$. Besides, the differences between males and females may have an influence on the covariance matrices. For this reason, the observations were centered in two ways: with the mean of the animals of the same site, and with the mean of the animals of the same site and sex. In the second case $\nu_j=n_j-2$, and the rest of the methodology does not change. The results of both analyses, with and without the atypical animal, are shown in Table~\ref{tab:possums}.

\begin{table}[!htbp]
\centering\small
\caption{Possum data: test of equal covariance matrices for five sites ($k=5$, $p=9$). $p$-values of the four calibrations, and of a permutation test ($9999$ permutations) based on the same statistic.}
\label{tab:possums}
\input{tab_possums.tex}
\end{table}

In the first analysis, the null hypothesis is rejected at level $0.05$ by the $\chi^2$ approximation, with a $p$-value of $4\cdot10^{-8}$, and by Box's correction, but not by the CLT and exact methods, with $p$-values $0.086$ and $0.099$. The evidence against the null hypothesis is stronger if the differences between sexes are taken into account, with an exact $p$-value of $0.043$, so the conclusion at level $0.05$ depends on this choice. In all the cases, however, the $p$-value of the $\chi^2$ approximation is smaller than the exact one by several orders of magnitude, and that of Box's correction is between $5$ and $34$ times smaller. The CLT method is the closest to the exact one.

All these $p$-values rely on normality. As a check, the last column of Table~\ref{tab:possums} contains those of a permutation test, where the centered observations, rescaled so that all of them have the same covariance matrix under the null hypothesis, are reallocated to the sites at random. For normal data with these sample sizes, the size of this test at level $0.05$ is close to the nominal one ($0.06$, from $500$ replicates). Its $p$-values are larger, between $0.13$ and $0.40$, which suggests that a part of the evidence found by the exact test is due to a lack of normality, in line with the results of Section~\ref{sec:robust}. Therefore, there is no clear evidence that the covariance matrices of these populations are different, whereas the $\chi^2$ approximation, and to a lesser extent Box's correction, would lead to the opposite conclusion.

\section{Code}

The \textsf{R} code (version 4.3.3, without additional packages) is in the folder \texttt{R} of the ancillary files, and the vole and possum data are in the folder \texttt{data}. The script \texttt{run\_all.R} reproduces all the numerical results, tables and figures of the paper and of this document in about ten minutes, and each script sets its own random seed. The file \texttt{README.md} shows which script produces each result.

\end{document}

%% file: tables/tab_size_main.tex
\begin{tabular}{rrrrrr}
\toprule
$p$ & $n$ & $\chi^2$ & Bartlett & RMT & Exact\\
\midrule
2 & 5 & 0.100 & 0.056 & 0.096 & 0.053\\
 & 10 & 0.067 & 0.053 & 0.099 & 0.052\\
 & 25 & 0.057 & 0.051 & 0.102 & 0.051\\
 & 50 & 0.052 & 0.050 & 0.096 & 0.050\\
\addlinespace
5 & 8 & 0.293 & 0.082 & 0.079 & 0.049\\
 & 15 & 0.119 & 0.054 & 0.078 & 0.049\\
 & 25 & 0.086 & 0.052 & 0.083 & 0.051\\
 & 50 & 0.065 & 0.050 & 0.082 & 0.049\\
\addlinespace
10 & 13 & 0.773 & 0.181 & 0.071 & 0.050\\
 & 15 & 0.606 & 0.114 & 0.071 & 0.051\\
 & 25 & 0.250 & 0.061 & 0.068 & 0.050\\
 & 50 & 0.109 & 0.048 & 0.063 & 0.046\\
 & 100 & 0.072 & 0.049 & 0.065 & 0.048\\
\addlinespace
20 & 23 & 1.000 & 0.525 & 0.061 & 0.048\\
 & 30 & 0.949 & 0.162 & 0.062 & 0.050\\
 & 50 & 0.533 & 0.070 & 0.061 & 0.050\\
 & 100 & 0.198 & 0.052 & 0.059 & 0.049\\
\bottomrule
\end{tabular}

%% file: tables/tab_equivalent_n.tex
\begin{tabular}{lrrrrrr}
\toprule
 & $p=2$ & $p=5$ & \multicolumn{3}{c}{$p=10$} & $p=20$\\
\cmidrule(lr){2-2}\cmidrule(lr){3-3}\cmidrule(lr){4-6}\cmidrule(lr){7-7}
 & $n=10$ & $n=15$ & $n=15$ & $n=25$ & $n=50$ & $n=50$\\
\midrule
Modified LRT (Haar measure) & 10\phantom{.0} & 15\phantom{.0} & 15\phantom{.0} & 25\phantom{.0} & 50\phantom{.0} & 50\phantom{.0}\\
Ordinary LRT & 9.8 & 14.9 & 15.0 & 24.9 & 49.9 & 50.0\\
Lebesgue measure & 8.8 & 13.1 & 13.5 & 21.6 & 44.2 & 42.9\\
Most powerful unbiased tests & 2\phantom{.0} & 5\phantom{.0} & 10\phantom{.0} & 10\phantom{.0} & 10\phantom{.0} & 20\phantom{.0}\\
Gupta and Bodnar & 2\phantom{.0} & 5\phantom{.0} & 10\phantom{.0} & 10\phantom{.0} & 10\phantom{.0} & 20\phantom{.0}\\
\bottomrule
\end{tabular}

%% file: tables/tab_size_one.tex
\begin{tabular}{rrrrrrrrrr}
\toprule
 & & \multicolumn{4}{c}{$\alpha = 0.05$} & \multicolumn{4}{c}{$\alpha = 0.01$}\\
\cmidrule(lr){3-6}\cmidrule(lr){7-10}
$p$ & $n$ & $\chi^2$ & Bart. & RMT & Exact & $\chi^2$ & Bart. & RMT & Exact\\
\midrule
2 & 5 & 0.100 & 0.056 & 0.096 & 0.053 & 0.030 & 0.012 & 0.054 & 0.011\\
 & 10 & 0.067 & 0.053 & 0.099 & 0.052 & 0.015 & 0.011 & 0.055 & 0.011\\
 & 25 & 0.057 & 0.051 & 0.102 & 0.051 & 0.012 & 0.009 & 0.055 & 0.009\\
 & 50 & 0.052 & 0.050 & 0.096 & 0.050 & 0.011 & 0.010 & 0.053 & 0.010\\
\addlinespace
5 & 8 & 0.293 & 0.082 & 0.079 & 0.049 & 0.132 & 0.023 & 0.032 & 0.011\\
 & 15 & 0.119 & 0.054 & 0.078 & 0.049 & 0.034 & 0.011 & 0.032 & 0.010\\
 & 25 & 0.086 & 0.052 & 0.083 & 0.051 & 0.021 & 0.012 & 0.032 & 0.011\\
 & 50 & 0.065 & 0.050 & 0.082 & 0.049 & 0.015 & 0.011 & 0.032 & 0.011\\
\addlinespace
10 & 13 & 0.773 & 0.181 & 0.071 & 0.050 & 0.580 & 0.067 & 0.025 & 0.010\\
 & 15 & 0.606 & 0.114 & 0.071 & 0.051 & 0.379 & 0.034 & 0.024 & 0.011\\
 & 25 & 0.250 & 0.061 & 0.068 & 0.050 & 0.095 & 0.013 & 0.022 & 0.010\\
 & 50 & 0.109 & 0.048 & 0.063 & 0.046 & 0.029 & 0.009 & 0.019 & 0.009\\
 & 100 & 0.072 & 0.049 & 0.065 & 0.048 & 0.017 & 0.011 & 0.020 & 0.011\\
\addlinespace
20 & 23 & 1.000 & 0.525 & 0.061 & 0.048 & 0.998 & 0.307 & 0.019 & 0.010\\
 & 30 & 0.949 & 0.162 & 0.062 & 0.050 & 0.852 & 0.053 & 0.018 & 0.011\\
 & 50 & 0.533 & 0.070 & 0.061 & 0.050 & 0.286 & 0.014 & 0.015 & 0.009\\
 & 100 & 0.198 & 0.052 & 0.059 & 0.049 & 0.063 & 0.012 & 0.016 & 0.011\\
\bottomrule
\end{tabular}

%% file: tables/tab_size_k.tex
\begin{tabular}{rrlrrrrrrrr}
\toprule
 & & & \multicolumn{4}{c}{$\alpha = 0.05$} & \multicolumn{4}{c}{$\alpha = 0.01$}\\
\cmidrule(lr){4-7}\cmidrule(lr){8-11}
$k$ & $p$ & $(n_1,\dots,n_k)$ & $\chi^2$ & Box & CLT & Exact & $\chi^2$ & Box & CLT & Exact\\
\midrule
2 & 2 & (10, 10) & 0.077 & 0.051 & 0.100 & 0.051 & 0.018 & 0.009 & 0.054 & 0.009\\
2 & 2 & (25, 25) & 0.058 & 0.050 & 0.098 & 0.050 & 0.012 & 0.009 & 0.053 & 0.009\\
2 & 2 & (10, 40) & 0.065 & 0.048 & 0.094 & 0.047 & 0.015 & 0.010 & 0.051 & 0.010\\
\addlinespace
2 & 5 & (10, 10) & 0.314 & 0.061 & 0.079 & 0.049 & 0.138 & 0.014 & 0.033 & 0.010\\
2 & 5 & (25, 25) & 0.101 & 0.050 & 0.077 & 0.050 & 0.028 & 0.010 & 0.032 & 0.010\\
2 & 5 & (10, 40) & 0.205 & 0.064 & 0.080 & 0.050 & 0.075 & 0.013 & 0.032 & 0.010\\
\addlinespace
2 & 10 & (15, 15) & 0.872 & 0.106 & 0.070 & 0.050 & 0.717 & 0.031 & 0.025 & 0.010\\
2 & 10 & (25, 25) & 0.412 & 0.060 & 0.069 & 0.051 & 0.200 & 0.012 & 0.022 & 0.010\\
2 & 10 & (50, 50) & 0.162 & 0.052 & 0.070 & 0.051 & 0.050 & 0.012 & 0.022 & 0.011\\
2 & 10 & (15, 60) & 0.628 & 0.113 & 0.073 & 0.051 & 0.398 & 0.032 & 0.024 & 0.010\\
\addlinespace
2 & 20 & (25, 25) & 1.000 & 0.331 & 0.060 & 0.048 & 1.000 & 0.148 & 0.018 & 0.010\\
2 & 20 & (50, 50) & 0.817 & 0.068 & 0.062 & 0.052 & 0.606 & 0.015 & 0.017 & 0.011\\
2 & 20 & (100, 100) & 0.322 & 0.055 & 0.063 & 0.052 & 0.134 & 0.011 & 0.016 & 0.010\\
2 & 20 & (25, 100) & 0.997 & 0.307 & 0.064 & 0.050 & 0.986 & 0.140 & 0.018 & 0.010\\
\addlinespace
3 & 2 & (10, 10, 10) & 0.080 & 0.051 & 0.097 & 0.051 & 0.020 & 0.011 & 0.050 & 0.011\\
3 & 2 & (25, 25, 25) & 0.058 & 0.049 & 0.097 & 0.049 & 0.013 & 0.009 & 0.049 & 0.009\\
3 & 2 & (10, 25, 40) & 0.067 & 0.052 & 0.101 & 0.051 & 0.015 & 0.011 & 0.051 & 0.010\\
\addlinespace
3 & 5 & (10, 10, 10) & 0.397 & 0.068 & 0.080 & 0.050 & 0.198 & 0.016 & 0.030 & 0.010\\
3 & 5 & (25, 25, 25) & 0.117 & 0.051 & 0.076 & 0.050 & 0.033 & 0.010 & 0.029 & 0.010\\
3 & 5 & (10, 25, 40) & 0.189 & 0.063 & 0.077 & 0.050 & 0.067 & 0.014 & 0.029 & 0.009\\
\addlinespace
3 & 10 & (15, 15, 15) & 0.958 & 0.131 & 0.066 & 0.049 & 0.872 & 0.040 & 0.022 & 0.011\\
3 & 10 & (25, 25, 25) & 0.534 & 0.064 & 0.067 & 0.051 & 0.295 & 0.014 & 0.021 & 0.010\\
3 & 10 & (50, 50, 50) & 0.198 & 0.052 & 0.066 & 0.051 & 0.066 & 0.012 & 0.021 & 0.011\\
3 & 10 & (15, 30, 60) & 0.630 & 0.106 & 0.068 & 0.050 & 0.396 & 0.030 & 0.020 & 0.010\\
\addlinespace
3 & 20 & (25, 25, 25) & 1.000 & 0.481 & 0.061 & 0.050 & 1.000 & 0.253 & 0.015 & 0.009\\
3 & 20 & (50, 50, 50) & 0.932 & 0.071 & 0.057 & 0.050 & 0.802 & 0.016 & 0.015 & 0.009\\
3 & 20 & (100, 100, 100) & 0.427 & 0.057 & 0.061 & 0.053 & 0.197 & 0.012 & 0.016 & 0.011\\
3 & 20 & (25, 50, 100) & 0.999 & 0.296 & 0.059 & 0.050 & 0.990 & 0.123 & 0.018 & 0.011\\
\bottomrule
\end{tabular}

%% file: tables/tab_size_large_p.tex
\begin{tabular}{rrrrrrrrrrrr}
\toprule
 & & \multicolumn{5}{c}{$\alpha = 0.05$} & \multicolumn{5}{c}{$\alpha = 0.01$}\\
\cmidrule(lr){3-7}\cmidrule(lr){8-12}
$p$ & $n$ & $\chi^2$ & Bart. & RMT & LW & Exact & $\chi^2$ & Bart. & RMT & LW & Exact\\
\midrule
20 & 10 & 0.253 & 0.065 & 0.072 & 0.056 & 0.051 & 0.099 & 0.015 & 0.025 & 0.019 & 0.010\\
 & 20 & 1.000 & 0.632 & 0.066 & 0.053 & 0.052 & 0.999 & 0.424 & 0.022 & 0.016 & 0.010\\
\addlinespace
50 & 20 & 0.447 & 0.065 & 0.059 & 0.053 & 0.050 & 0.221 & 0.014 & 0.017 & 0.013 & 0.010\\
 & 40 & 1.000 & 0.529 & 0.056 & 0.052 & 0.050 & 1.000 & 0.294 & 0.014 & 0.013 & 0.010\\
\addlinespace
100 & 20 & 0.174 & 0.055 & 0.063 & 0.057 & 0.053 & 0.057 & 0.011 & 0.016 & 0.016 & 0.010\\
 & 50 & 0.999 & 0.138 & 0.051 & 0.052 & 0.047 & 0.996 & 0.039 & 0.011 & 0.012 & 0.009\\
\addlinespace
200 & 20 & 0.101 & 0.052 & 0.062 & 0.056 & 0.052 & 0.025 & 0.011 & 0.018 & 0.016 & 0.011\\
 & 50 & 0.729 & 0.062 & 0.052 & 0.051 & 0.048 & 0.475 & 0.013 & 0.011 & 0.012 & 0.009\\
\bottomrule
\end{tabular}

%% file: tables/tab_robustness.tex
\begin{tabular}{rrrrrrrrrrrrr}
\toprule
 & & \multicolumn{4}{c}{Normal} & \multicolumn{4}{c}{Multivariate $t_5$} & \multicolumn{3}{c}{Skewed}\\
\cmidrule(lr){3-6}\cmidrule(lr){7-10}\cmidrule(lr){11-13}
$p$ & $n$ & $\chi^2$ & Bart. & RMT & Exact & $\chi^2$ & Bart. & RMT & Exact & Bart. & RMT & Exact\\
\midrule
5 & 25 & 0.084 & 0.049 & 0.082 & 0.047 & 0.526 & 0.448 & 0.523 & 0.444 & 0.250 & 0.323 & 0.247\\
5 & 50 & 0.058 & 0.045 & 0.072 & 0.045 & 0.586 & 0.550 & 0.616 & 0.549 & 0.291 & 0.366 & 0.290\\
5 & 100 & 0.055 & 0.049 & 0.077 & 0.049 & 0.663 & 0.650 & 0.707 & 0.650 & 0.315 & 0.384 & 0.315\\
10 & 25 & 0.260 & 0.063 & 0.071 & 0.051 & 0.900 & 0.711 & 0.728 & 0.681 & 0.283 & 0.300 & 0.252\\
10 & 50 & 0.112 & 0.049 & 0.067 & 0.047 & 0.904 & 0.835 & 0.861 & 0.832 & 0.322 & 0.364 & 0.315\\
10 & 100 & 0.076 & 0.052 & 0.070 & 0.051 & 0.939 & 0.917 & 0.933 & 0.916 & 0.347 & 0.395 & 0.346\\
\bottomrule
\end{tabular}

%% file: tables/tab_possums.tex
\begin{tabular}{llrrrrrr}
\toprule
Means removed & Atypical animal & $-2\log\lambda_k^*$ & $\chi^2$ & Box & CLT & Exact & Permutation\\
\midrule
Site & Included & 300.84 & $4\cdot10^{-8}$ & 0.019 & 0.086 & 0.099 & 0.399\\
Site & Excluded & 303.35 & $2\cdot10^{-8}$ & 0.015 & 0.073 & 0.087 & 0.322\\
Site and sex & Included & 336.72 & $1\cdot10^{-11}$ & 0.0017 & 0.030 & 0.043 & 0.193\\
Site and sex & Excluded & 343.21 & $3\cdot10^{-12}$ & 0.0009 & 0.018 & 0.030 & 0.126\\
\bottomrule
\end{tabular}

%% file: main.bbl
\begin{thebibliography}{}

\bibitem[Abate and Whitt, 1992]{abate1992}
Abate, J. and Whitt, W. (1992).
\newblock The {F}ourier-series method for inverting transforms of probability
  distributions.
\newblock {\em Queueing Systems}, 10:5--87.

\bibitem[Airoldi et~al., 1995]{airoldi1995}
Airoldi, J.-P., Flury, B.~D., and Salvioni, M. (1995).
\newblock Discrimination between two species of \emph{{M}icrotus} using both
  classified and unclassified observations.
\newblock {\em Journal of Theoretical Biology}, 177(3):247--262.

\bibitem[Anderson, 2003]{anderson2003}
Anderson, T.~W. (2003).
\newblock {\em An Introduction to Multivariate Statistical Analysis}.
\newblock Wiley, Hoboken, 3rd edition.

\bibitem[Bai et~al., 2009]{bai2009}
Bai, Z., Jiang, D., Yao, J.-F., and Zheng, S. (2009).
\newblock Corrections to {LRT} on large-dimensional covariance matrix by {RMT}.
\newblock {\em The Annals of Statistics}, 37(6B):3822--3840.

\bibitem[Bartlett, 1937]{bartlett1937}
Bartlett, M.~S. (1937).
\newblock Properties of sufficiency and statistical tests.
\newblock {\em Proceedings of the Royal Society of London. Series A},
  160:268--282.

\bibitem[Box, 1949]{box1949}
Box, G. E.~P. (1949).
\newblock A general distribution theory for a class of likelihood criteria.
\newblock {\em Biometrika}, 36:317--346.

\bibitem[Cai et~al., 2013]{cai2013}
Cai, T., Liu, W., and Xia, Y. (2013).
\newblock Two-sample covariance matrix testing and support recovery in
  high-dimensional and sparse settings.
\newblock {\em Journal of the American Statistical Association}, 108:265--277.

\bibitem[Chen et~al., 2010]{chen2010}
Chen, S.~X., Zhang, L.-X., and Zhong, P.-S. (2010).
\newblock Tests for high-dimensional covariance matrices.
\newblock {\em Journal of the American Statistical Association}, 105:810--819.

\bibitem[Das~Gupta, 1969]{dasgupta1969}
Das~Gupta, S. (1969).
\newblock Properties of power functions of some tests concerning dispersion
  matrices of multivariate normal distributions.
\newblock {\em The Annals of Mathematical Statistics}, 40(2):697--701.

\bibitem[Das~Gupta and Giri, 1973]{dasgupta1973}
Das~Gupta, S. and Giri, N. (1973).
\newblock Properties of tests concerning covariance matrices of normal
  distributions.
\newblock {\em The Annals of Statistics}, 1(6):1222--1224.

\bibitem[Flury, 2012]{flury2012}
Flury, B. (2012).
\newblock Flury: Data sets from {F}lury, 1997.
\newblock R package version 0.1-3, CRAN archive.

\bibitem[Friendly and Sigal, 2020]{friendly2020}
Friendly, M. and Sigal, M. (2020).
\newblock Visualizing tests for equality of covariance matrices.
\newblock {\em The American Statistician}, 74(2):144--155.

\bibitem[Ghosh, 1961]{ghosh1961}
Ghosh, J.~K. (1961).
\newblock On the relation among shortest confidence intervals of different
  types.
\newblock {\em Calcutta Statistical Association Bulletin}, 10(4):147--152.

\bibitem[Gupta and Bodnar, 2014]{gupta2014}
Gupta, A.~K. and Bodnar, T. (2014).
\newblock An exact test about the covariance matrix.
\newblock {\em Journal of Multivariate Analysis}, 125:176--189.

\bibitem[Gupta and Tang, 1984]{gupta1984}
Gupta, A.~K. and Tang, J. (1984).
\newblock Distribution of likelihood ratio statistic for testing equality of
  covariance matrices of multivariate {G}aussian models.
\newblock {\em Biometrika}, 71(3):555--559.

\bibitem[Henze and Zirkler, 1990]{henze1990}
Henze, N. and Zirkler, B. (1990).
\newblock A class of invariant consistent tests for multivariate normality.
\newblock {\em Communications in Statistics -- Theory and Methods},
  19(10):3595--3617.

\bibitem[Hodges and Lehmann, 1970]{hodges1970}
Hodges, Jr., J.~L. and Lehmann, E.~L. (1970).
\newblock Deficiency.
\newblock {\em The Annals of Mathematical Statistics}, 41(3):783--801.

\bibitem[Hooper, 1982]{hooper1982}
Hooper, P.~M. (1982).
\newblock Invariant confidence sets with smallest expected measure.
\newblock {\em The Annals of Statistics}, 10(4):1283--1294.

\bibitem[Isaacson, 1951]{isaacson1951}
Isaacson, S.~L. (1951).
\newblock On the theory of unbiased tests of simple statistical hypotheses
  specifying the values of two or more parameters.
\newblock {\em The Annals of Mathematical Statistics}, 22(2):217--234.

\bibitem[Jiang and Yang, 2013]{jiang2013}
Jiang, T. and Yang, F. (2013).
\newblock Central limit theorems for classical likelihood ratio tests for
  high-dimensional normal distributions.
\newblock {\em The Annals of Statistics}, 41(4):2029--2074.

\bibitem[Ledoit and Wolf, 2002]{ledoit2002}
Ledoit, O. and Wolf, M. (2002).
\newblock Some hypothesis tests for the covariance matrix when the dimension is
  large compared to the sample size.
\newblock {\em The Annals of Statistics}, 30(4):1081--1102.

\bibitem[Lehmann and Romano, 2022]{lehmann2022}
Lehmann, E.~L. and Romano, J.~P. (2022).
\newblock {\em Testing Statistical Hypotheses}.
\newblock Springer, Cham, 4th edition.

\bibitem[Lindenmayer et~al., 1995]{lindenmayer1995}
Lindenmayer, D.~B., Viggers, K.~L., Cunningham, R.~B., and Donnelly, C.~F.
  (1995).
\newblock Morphological variation among populations of the mountain brushtail
  possum, \emph{{T}richosurus caninus} {O}gilby ({P}halangeridae:
  {M}arsupialia).
\newblock {\em Australian Journal of Zoology}, 43(5):449--458.

\bibitem[Loots, 2026]{loots2026}
Loots, M.~T. (2026).
\newblock regstat: An exact test for a change in covariance (dependence)
  structure.
\newblock R package version 0.1.0, CRAN.

\bibitem[Maindonald and Braun, 2025]{daag2025}
Maindonald, J.~H. and Braun, W.~J. (2025).
\newblock {DAAG}: Data analysis and graphics data and functions.
\newblock R package version 1.25.7, CRAN.

\bibitem[Mardia, 1970]{mardia1970}
Mardia, K.~V. (1970).
\newblock Measures of multivariate skewness and kurtosis with applications.
\newblock {\em Biometrika}, 57(3):519--530.

\bibitem[Marques et~al., 2011]{marques2011}
Marques, F.~J., Coelho, C.~A., and Arnold, B.~C. (2011).
\newblock A general near-exact distribution theory for the most common
  likelihood ratio test statistics used in multivariate analysis.
\newblock {\em TEST}, 20(1):180--203.

\bibitem[Mauchly, 1940]{mauchly1940}
Mauchly, J.~W. (1940).
\newblock Significance test for sphericity of a normal $n$-variate
  distribution.
\newblock {\em The Annals of Mathematical Statistics}, 11:204--209.

\bibitem[Mityagin, 2020]{mityagin2020}
Mityagin, B.~S. (2020).
\newblock The zero set of a real analytic function.
\newblock {\em Mathematical Notes}, 107:529--530.

\bibitem[Muirhead, 1982]{muirhead1982}
Muirhead, R.~J. (1982).
\newblock {\em Aspects of Multivariate Statistical Theory}.
\newblock Wiley, New York.

\bibitem[Nagao, 1967]{nagao1967}
Nagao, H. (1967).
\newblock Monotonicity of the modified likelihood ratio test for a covariance
  matrix.
\newblock {\em Journal of Science of the Hiroshima University, Series A-I},
  31:147--150.

\bibitem[Nagarsenker and Pillai, 1973]{nagarsenker1973b}
Nagarsenker, B.~N. and Pillai, K. C.~S. (1973).
\newblock Distribution of the likelihood ratio criterion for testing a
  hypothesis specifying a covariance matrix.
\newblock {\em Biometrika}, 60(2):359--364.

\bibitem[Nagarsenker and Pillai, 1974]{nagarsenker1974}
Nagarsenker, B.~N. and Pillai, K. C.~S. (1974).
\newblock Distribution of the likelihood ratio criterion for testing
  ${\Sigma}={\Sigma}_0$, ${\mu}={\mu}_0$.
\newblock {\em Journal of Multivariate Analysis}, 4(1):114--122.

\bibitem[Olkin and Rubin, 1964]{olkin1964}
Olkin, I. and Rubin, H. (1964).
\newblock Multivariate beta distributions and independence properties of the
  {W}ishart distribution.
\newblock {\em The Annals of Mathematical Statistics}, 35:261--269.

\bibitem[Panaretos and Zemel, 2020]{panaretos2020}
Panaretos, V.~M. and Zemel, Y. (2020).
\newblock {\em An Invitation to Statistics in {W}asserstein Space}.
\newblock Springer, Cham.

\bibitem[Perlman, 1980]{perlman1980}
Perlman, M.~D. (1980).
\newblock Unbiasedness of the likelihood ratio tests for equality of several
  covariance matrices and equality of several multivariate normal populations.
\newblock {\em The Annals of Statistics}, 8(2):247--263.

\bibitem[Pham-Gia and Turkkan, 2009]{phamgia2009}
Pham-Gia, T. and Turkkan, N. (2009).
\newblock Testing a covariance matrix: exact null distribution of its
  likelihood criterion.
\newblock {\em Journal of Statistical Computation and Simulation},
  79(11):1331--1340.

\bibitem[Pham-Gia and Turkkan, 2011]{phamgia2011}
Pham-Gia, T. and Turkkan, N. (2011).
\newblock Testing the equality of several covariance matrices.
\newblock {\em Journal of Statistical Computation and Simulation},
  81(10):1233--1246.

\bibitem[Pratt, 1961]{pratt1961}
Pratt, J.~W. (1961).
\newblock Length of confidence intervals.
\newblock {\em Journal of the American Statistical Association},
  56(295):549--567.

\bibitem[Srivastava, 2006]{srivastava2006}
Srivastava, M.~S. (2006).
\newblock Some tests criteria for the covariance matrix with fewer observations
  than the dimension.
\newblock {\em Acta et Commentationes Universitatis Tartuensis de Mathematica},
  10:77--93.

\bibitem[Srivastava et~al., 1978]{srivastava1978}
Srivastava, M.~S., Khatri, C.~G., and Carter, E.~M. (1978).
\newblock On monotonicity of the modified likelihood ratio test for the
  equality of two covariances.
\newblock {\em Journal of Multivariate Analysis}, 8(2):262--267.

\bibitem[Sugiura and Nagao, 1968]{sugiura1968}
Sugiura, N. and Nagao, H. (1968).
\newblock Unbiasedness of some test criteria for the equality of one or two
  covariance matrices.
\newblock {\em The Annals of Mathematical Statistics}, 39(5):1686--1692.

\bibitem[Tate and Klett, 1959]{tate1959}
Tate, R.~F. and Klett, G.~W. (1959).
\newblock Optimal confidence intervals for the variance of a normal
  distribution.
\newblock {\em Journal of the American Statistical Association}, 54:674--682.

\bibitem[Witkovsk{\'y}, 2018]{witkovsky2018}
Witkovsk{\'y}, V. (2018).
\newblock Exact distribution of selected multivariate test criteria by
  numerical inversion of their characteristic functions.
\newblock arXiv:1801.02248.

\bibitem[Zheng et~al., 2015]{zheng2015}
Zheng, S., Bai, Z., and Yao, J. (2015).
\newblock Substitution principle for {CLT} of linear spectral statistics of
  high-dimensional sample covariance matrices with applications to hypothesis
  testing.
\newblock {\em The Annals of Statistics}, 43(2):546--591.

\end{thebibliography}
